\documentclass[11pt,a4paper]{article}
\usepackage[T1]{fontenc}
\usepackage{lmodern}
\usepackage[margin=24mm,top=24mm,bottom=25mm,footskip=12mm]{geometry}
\usepackage{amsmath,amssymb,amsthm,graphicx,booktabs,longtable,array,caption}
\usepackage{enumitem,needspace}
\usepackage[colorlinks=true,linkcolor=blue,citecolor=blue,urlcolor=blue,
  pdftitle={The existence of perfect difference matrices with four rows}]{hyperref}
\newtheorem{theorem}{Theorem}[section]
\newtheorem{lemma}[theorem]{Lemma}

\newcommand{\A}{\mathcal A}
\newcommand{\Z}{\mathbb Z}
\newcommand{\PDM}{\operatorname{PDM}}
\newcommand{\Sym}{\mathcal S}
\newcommand{\card}[1]{\lvert #1\rvert}
\setlist[enumerate]{leftmargin=2.7em,itemsep=1pt,topsep=2pt}
\newcommand{\plaincolumns}{\renewcommand{\LTcaptype}{pdmgrid}}
\newcommand{\nextpagehint}[1]{%
  \multicolumn{#1}{@{}r@{}}{\itshape (continued on next page)}\\}
\newcommand{\pdmfoot}[1]{%
  \bottomrule
  \nextpagehint{#1}\endfoot
  \bottomrule\endlastfoot}

\newenvironment{parameters}{%
  \par\begingroup\plaincolumns
  \fontsize{8.6}{10.3}\selectfont
  \setlength{\tabcolsep}{0pt}\renewcommand{\arraystretch}{1.22}
  \begin{longtable}{@{}>{\centering\arraybackslash}p{.023\linewidth}%
      *{9}{@{\hspace{.011\linewidth}}*{3}{>{\centering\arraybackslash}p{.0325\linewidth}}}@{}}
  \toprule
  $x$ & $a_1$ & $a_2$ & $a_3$ & $b_1$ & $b_2$ & $b_3$ & $c_1$ & $c_2$ & $c_3$
      & $d_1$ & $d_2$ & $d_3$ & $e_1$ & $e_2$ & $e_3$ & $f_1$ & $f_2$ & $f_3$
      & $g_1$ & $g_2$ & $g_3$ & $h_1$ & $h_2$ & $h_3$ & $k_1$ & $k_2$ & $k_3$\\
  \midrule\endhead
  \pdmfoot{28}%
}{\end{longtable}\endgroup}

\newcommand{\blockcase}[1]{%
  \noalign{\penalty0\hrule height .5pt\nobreak}%
  \multicolumn{3}{@{\hspace{3pt}}l@{}}{\rule[-4.5pt]{0pt}{14.5pt}#1}\\*%
  \noalign{\hrule height .5pt\nobreak}}
\newenvironment{remainingblocks}{%
  \par\begingroup\plaincolumns
  \fontsize{8.75}{10.3}\selectfont
  \setlength{\tabcolsep}{0pt}\renewcommand{\arraystretch}{1.26}
  \setlength{\LTpre}{6pt}\setlength{\LTpost}{5pt}
  \begin{longtable}{@{}p{.354\linewidth}p{.354\linewidth}p{.292\linewidth}@{}}
  \endfirsthead
  \noalign{\hrule height .5pt}\endhead
  \pdmfoot{3}%
}{\end{longtable}\endgroup}

\newenvironment{smallblocks}{%
  \par\begingroup\plaincolumns
  \fontsize{8.65}{10.3}\selectfont
  \setlength{\tabcolsep}{0pt}\renewcommand{\arraystretch}{1.10}
  \setlength{\LTpre}{9pt}
  \begin{longtable}{@{}>{\raggedleft\arraybackslash}p{.085\linewidth}%
      @{\hspace{.03\linewidth}}*{4}{p{.186\linewidth}}p{.141\linewidth}@{}}
  \nextpagehint{6}\endfoot
  \endlastfoot
}{\end{longtable}\endgroup}

\title{The existence of perfect difference matrices with four rows}
\author{%
	Zian~Zhang, Junling~Zhou and Yanxun~Chang\\[1em]
	{\small\textit{School of Mathematics and Statistics,
			Beijing Jiaotong University,}}\\
	{\small\textit{Beijing, 100044, P.R.~China}}\\
	{\small\textit{zazhang@bjtu.edu.cn;\enspace
			jlzhou@bjtu.edu.cn;\enspace
			yxchang@bjtu.edu.cn}}
}
\date{}
\begin{document}
	\maketitle
	\vspace{-2em}
	
\begin{abstract}
Let $v$ be a positive odd integer. A perfect difference matrix with four rows and $v$ columns is an integer matrix in which the differences between any two distinct rows form a permutation of the integers from $-(v-1)/2$ to $(v-1)/2$. We prove that such a matrix exists if and only if $v\notin\{3,9,11\}$. The proof employs perfect difference packings with block size four and prescribed difference leaves.
As an application, we prove Laufer's 1982 conjecture on
extremal perfect systems of difference sets. More precisely,
for block size four and threshold $c\geq 1$, the minimum
number of blocks is $2c-1$ if $c\ne 2$ and $5$ if $c=2$.
\end{abstract}


\section{Introduction}\label{sec:construction_intro}

For integers $a\le b$, write $[a,b]=\{i\in\Z:a\le i\le b\}$.
Throughout this paper, let $v=2R+1$ be a positive odd integer and put
$J_v=[-R,R]$. Following Liu et al.~\cite[Definition~6.2]{Liu}, an
$m\times v$ matrix $P=(p_{ij})$ with entries in $[0,v-1]$ is called
a \emph{perfect difference matrix}, denoted by $\PDM(m,v)$, if for
any two distinct rows $r$ and $s$, the list
\[
(p_{r1}-p_{s1},\,p_{r2}-p_{s2},\,\ldots,\,p_{rv}-p_{sv})
\]
is a permutation of $J_v$. All differences are taken in $\Z$.
A $\PDM(m,v)$ is said to be \emph{homogeneous} if each row is a
permutation of $[0,v-1]$.

Homogeneous perfect difference matrices arise in the construction of
radar arrays~\cite{GeLingMiao,ZhangTu}. A sequence $(X_1,\ldots,X_m)$
of permutations of a set $I$ of $v$ integers is called an
\emph{additive sequence of permutations} with basis $I$ if each
coordinatewise sum $X_i+\cdots+X_j$, $1\le i\le j\le m$, is a
permutation of $I$. For $m\ge2$, the only possible interval basis is
$J_v$~\cite[Theorem~2]{KotzigTurgeon}. We denote a sequence of this
type with basis $J_v$ by $\operatorname{ASP}(m,v)$.

If we translate each column of a $\PDM(m+1,v)$ so that its first
entry is $R$, the remaining rows form a homogeneous $\PDM(m,v)$.
Together with
\cite[Lemma~2.1]{ChenWuFan} and \cite[Theorem~3.10]{GeMiaoSun},
this observation gives the following lemma.

\begin{lemma}\label{lem:pdm-asp}
	For every positive integer $m$, the existence of a $\PDM(m+1,v)$
	is equivalent to that of a homogeneous $\PDM(m,v)$ and hence to
	that of an $\operatorname{ASP}(m,v)$.
\end{lemma}

In 1978, Kotzig and Laufer~\cite{KotzigLaufer} constructed an
$\operatorname{ASP}(2,v)$ for every odd $v$. In Question~2, they
asked for which odd orders $v>1$ additive pairs exist and how many
such pairs there are. In our notation, two permutations $X$ and $Y$
of $J_v$ form an \emph{additive pair} if and only if $(X,F,Y)$ is
an $\operatorname{ASP}(3,v)$, where $F$ is a fixed permutation of
$J_v$. The choice of $F$ is immaterial since a simultaneous permutation
of the coordinates preserves the defining property of an
$\operatorname{ASP}(3,v)$.
Kotzig and Laufer reported that no such pair exists
for $v=3,9,11$. Among the odd orders $5\le v<200$, Ge, Miao and
Sun~\cite[Theorem~3.21(2)]{GeMiaoSun} left only $v=59$ undecided.
Wang and Chang~\cite[Theorem~2.10]{WangChang} proved existence for
every odd $v$ with $5\le v\le201$ except $9$ and $11$.
Sun, Yu and Wu~\cite[Theorem~2.16]{Sun} extended the range to
$5\le v<1000$, with $33$ possible exceptions in addition to $9$ and $11$.

Kotzig and Turgeon~\cite{KotzigTurgeon79} and Abrham~\cite{Abrham}
studied the connection between additive sequences of permutations and
perfect systems of difference sets. Mathon~\cite[Theorem~10(ii)]{Mathon}
showed that a $(v,4,1)$-perfect difference family (PDF) yields an
$\operatorname{ASP}(3,v)$. In such a family, the positive differences
from the blocks partition $[1,R]$, so that $v\equiv1\pmod{12}$.
Recently, Liu, Feng, Wang and Zhang~\cite{Liu} proved that a
$(v,4,1)$-PDF exists if and only if $v\ge13$,
$v\equiv1\pmod{12}$ and $v\notin\{25,37\}$. Combining this result with the known existence
of an $\operatorname{ASP}(3,v)$ for $v=25,37$~\cite[Theorem~2.10]{WangChang},
they established the existence of a homogeneous $\PDM(3,v)$ for
every $v\equiv1\pmod{12}$. By Lemma~\ref{lem:pdm-asp}, their result
can be restated as follows.

\begin{theorem}\label{thm:liu-one}
	\textup{\cite[Theorem~6.3]{Liu}}
	A $\PDM(4,v)$ exists for every $v\equiv1\pmod{12}$.
\end{theorem}

To settle the remaining cases, we adapt the direct constructions
for cyclic designs in~\cite{Chang,ZhangZhouChang2026,Zhao} to
construct perfect difference packings with prescribed difference
leaves. Combining these packings with a general construction of
perfect difference matrices, we completely determine the existence
spectrum of perfect difference matrices with four rows.
Our main result is stated as follows.

\begin{theorem}\label{thm:main}
	For a positive odd integer $v$, a $\PDM(4,v)$ exists if and only if
	$v\notin\{3,9,11\}$.
\end{theorem}

By Lemma~\ref{lem:pdm-asp}, Theorem~\ref{thm:main} answers the
existence part of Question~2 of Kotzig and Laufer~\cite{KotzigLaufer}.

As an application of Theorem~\ref{thm:main}, we determine the
minimum number of blocks in a perfect system of difference sets
with block size four for every positive integer threshold $c$,
thereby proving a conjecture of Laufer~\cite{Laufer1982} posed in 1982.

Section~2 gives a construction of perfect difference matrices from
perfect difference packings. In Section~3, we construct the required
packings and prove Theorem~\ref{thm:main}. Section~4 is devoted to
the proof of Laufer's conjecture.

\section{A construction of perfect difference matrices}\label{sec:construction}

In this section, we develop a general method for obtaining
perfect difference matrices from perfect difference packings
with prescribed difference leaves. We begin with the relevant
definitions.

Let $\A$ be a collection of $4$-subsets of $[0,R]$, called
\emph{base blocks}. For each $A\in\A$, let
$\Delta A^+=\{a-b:a,b\in A,\ a>b\}$ be the multiset of
positive differences of $A$. If every integer in $[1,R]$
occurs at most once in
\[
\Delta\A^+=\biguplus_{A\in\A}\Delta A^+
=\biguplus_{A\in\A}\{a-b:a,b\in A,\ a>b\},
\]
where $\biguplus$ denotes multiset union, then $\A$ is called
a $(v,4,1)$-\emph{perfect difference packing} (briefly PDP).
The set $L=[1,R]\setminus\Delta\A^+$ is called the
\emph{positive difference leave} of $\A$. In particular, if
$L=\varnothing$, then $\A$ is a $(v,4,1)$-perfect difference
family.

Let $\Delta\A$ denote the set of all differences $a-b$ with
$a,b\in A$, $a\ne b$ and $A\in\A$, taken in $\Z_v$.
Identifying $\Z_v$ with its representatives in $[-R,R]$, we
have $\Delta\A=\Delta\A^+\cup(-\Delta\A^+)$. The
\emph{difference leave} of $\A$ is thus
$\Z_v\setminus\Delta\A=\Sym(L)$, where
$\Sym(L)=\{0\}\cup L\cup(-L)$. Since each base block contributes
six positive differences, $\card{\A}=(R-\card{L})/6$.

The following lemma is based on the construction of Wang and
Chang~\cite[proof of Lemma~2.2]{WangChang} with $n=k=4$,
which was also used by Ge, Miao and Sun~\cite[Theorem~3.13]{GeMiaoSun}
for packings with regular difference leaves.

\begin{lemma}\label{lem:combine}
	Suppose that there exist a $(v,4,1)$-PDP with positive difference leave $L$ and a $4\times(2\card{L}+1)$ integer matrix $H$ such that the differences between any two distinct rows of $H$ form a permutation of $\Sym(L)$. Then there exists a $\PDM(4,v)$.
\end{lemma}

\begin{proof}
	Let $\A$ be such a packing. For each base block
	$A=\{a_1,a_2,a_3,a_4\}\in\A$, form a $4\times12$ matrix $P_A$
	whose columns are $(a_{\pi(1)},a_{\pi(2)},a_{\pi(3)},a_{\pi(4)})^{\rm T}$,
	where $\pi$ runs through all $12$ even permutations of $[1,4]$.
	
	Fix two distinct rows $r,s\in[1,4]$ and two distinct elements
	$a_i,a_j\in A$. Among all permutations of $[1,4]$, exactly two
	satisfy $\pi(r)=i$ and $\pi(s)=j$, since the remaining two
	elements can be assigned to the remaining two positions in two
	ways. These two permutations differ by a transposition, so
	exactly one of them is even. Hence the ordered pair $(a_i,a_j)$
	occurs exactly once in rows $r$ and $s$ of $P_A$. It follows
	that the differences between any two distinct rows of $P_A$
	give all twelve ordered differences from $A$.
	
	Since $\A$ has positive difference leave $L$, juxtaposing all
	the matrices $P_A$, $A\in\A$, gives an array in which the
	differences between any two distinct rows cover
	$[-R,R]\setminus\Sym(L)$ exactly once. For each column of $H$, subtract its least entry from every
	entry in that column. This preserves all row differences.
	Since each resulting entry is a nonnegative difference
	between two entries in the same column of $H$, it belongs
	to $\{0\}\cup L\subseteq[0,R]$. Appending the resulting
	matrix supplies the missing differences in $\Sym(L)$.
	This gives the desired $\PDM(4,v)$.
\end{proof}

For a positive integer $d$ and a set $S$ of integers, write
$dS=\{da:a\in S\}$. If $L=d[1,s]$ and $P$ is a $\PDM(4,2s+1)$,
then $H=dP$ satisfies the condition of Lemma~\ref{lem:combine}.

Since $\card{L}\equiv R\pmod{6}$, the smallest admissible
sizes of $L$ for $v\equiv 3,7,9,11\pmod{12}$ are $1,3,4,5$,
respectively. However, the above construction applies at these
sizes only when $v\equiv7\pmod{12}$, since no $\PDM(4,u)$
exists for $u\in\{3,9,11\}$. To overcome this obstacle, we
adopt two strategies. The first is to increase the size of $L$
by six, as in the cases $v\equiv3,9\pmod{12}$. The second is
to choose $L$ of a different form and construct $H$ directly,
as in the cases $v\equiv3,11\pmod{12}$. The following lemma
illustrates the second strategy.

\begin{lemma}\label{lem:irregular}
	Let $d$ be a positive integer. If there exists a $(v,4,1)$-PDP with one of the following positive difference leaves, then there exists a $\PDM(4,v)$.
	\begin{enumerate}[label=\textup{(\roman*)}]
	\item $d\{1,2,4,5,6\}$.
	\item $\{1,2,d,d+1,d+2,d+3,2d+3\}$, where $d\ge3$.
	\end{enumerate}
\end{lemma}

\begin{proof}
	Let $L$ be the given positive difference leave.
	To construct the matrix $H$ in Lemma~\ref{lem:combine}, we may
	assume that its first row consists entirely of zeros.
	Each column $(0,x,y,z)^{\rm T}$ then contributes six differences
	$x,y,z,y-x,z-x,z-y$, one for each pair of rows. Thus we select
	$2\card{L}+1$ triples $(x,y,z)\in\Sym(L)^3$ such that
	$y-x,z-x,z-y\in\Sym(L)$ and no difference is repeated for
	the same pair of rows.
	
	In case (i), it suffices to consider $d=1$, for which
	$\Sym(L)=\{0,\pm1,\pm2,\pm4,\pm5,\pm6\}$. Selecting the
	required $11$ triples and multiplying all entries by $d$ gives
	\[
	H=d\begin{pmatrix}
		0&0&0&0&0&0&0&0&0&0&0\\
		-6&-2&-5&-4&-1&1&5&2&0&4&6\\
		-6&-1&0&-5&5&-4&1&6&2&-2&4\\
		-4&4&-6&1&0&-5&5&6&-2&-1&2
	\end{pmatrix}.
	\]
	
	In case (ii), put $a=d$, $b=d+1$, $c=d+2$, $e=d+3$ and
	$f=2d+3$. In selecting the triples, we use the relations
	$b-a=c-b=e-c=1$ and $a+e=b+c=f$. For example, the triple
	$(-c,-a,-f)$ gives the three additional differences
	$c-a=2$, $c-f=-b$ and $a-f=-e$, all belonging to $\Sym(L)$.
	One such choice of the $15$ triples gives
	\[
	\setlength{\arraycolsep}{3.9pt}
	H=\begin{pmatrix}
		0&0&0&0&0&0&0&0&0&0&0&0&0&0&0\\
		-f&-c&1&2&e&-a&f&a&-e&-2&b&-b&-1&0&c\\
		-f&-a&b&1&2&-c&a&-e&-2&-1&f&c&-b&e&0\\
		-e&-f&-c&0&-a&-b&f&-2&a&-1&e&1&c&b&2
	\end{pmatrix}.
	\]
	
	In either case, it is readily checked that the differences
	between any two distinct rows of $H$ form a permutation of
	$\Sym(L)$. The assertion follows from Lemma~\ref{lem:combine}.
\end{proof}

\section{Perfect difference packings with prescribed difference leaves}\label{sec:pdp}

\begin{lemma}\label{lem:pack3}
	For $v\equiv 7\pmod{12}$ and $v\ge 211$, there exists a $(v,4,1)$-PDP with difference leave
	$\{0,\pm d,\pm2d,\pm3d\}$ and positive difference leave $\{d,2d,3d\}$.
	Here $d=4$ for $v=211$ and $d=3t+1$ for $v=108t+12x+7$ with $t\ge 2$ and $0\le x\le8$.
\end{lemma}

\begin{proof}
	For $v=211$, the following $17$ base blocks give the required PDP with $d=4$.
	\[
	\begin{aligned}
		&\{0,2,44,60\},   &&\{0,3,39,87\},   	&&\{0,5,43,100\},  &&\{0,6,62,99\},\\
		&\{0,7,72,92\},   &&\{0,9,70,103\},  	&&\{0,10,73,91\},  &&\{0,13,79,96\},\\
		&\{0,14,67,102\}, &&\{0,15,26,90\},  	&&\{0,19,68,97\},  &&\{0,21,71,98\},\\
		&\{0,23,74,105\}, &&\{0,24,76,104\}, 	&&\{0,30,55,89\},  &&\{0,32,54,101\},\\
		&\{0,40,41,86\}.
	\end{aligned}
	\]
	
	For $v\ge 223$, let $v=108t+12x+7$ with $t\ge 2$ and $0\le x\le8$.
	The required PDP contains $9t+x$ base blocks. Following the method of Zhang et al.~\cite[Lemma~2.5]{ZhangZhouChang}, we obtain the first $9t-18$ base blocks as follows.
	\begin{equation}\label{eq:forms}
	\begin{array}{r@{\,}l@{\quad}l@{\quad}l@{\quad}l}
	A_{1,i}&=\{0,&29t+a_1+i,&41t+a_2+2i,&a_3+3i\},\\
	A_{2,i}&=\{0,&35t+b_1+i,&15t+b_2+2i,&b_3+3i\},\\
	A_{3,i}&=\{0,&49t+c_1+i,&31t+c_2+2i,&c_3+3i\},\\
	A_{4,i}&=\{0,&38t+d_1+i,&15t+d_2+2i,&3t+d_3+3i\},\\
	A_{5,i}&=\{0,&50t+e_1+i,&25t+e_2+2i,&3t+e_3+3i\},\\
	A_{6,i}&=\{0,&52t+f_1+i,&41t+f_2+2i,&3t+f_3+3i\},\\
	A_{7,i}&=\{0,&39t+g_1+i,&25t+g_2+2i,&6t+g_3+3i\},\\
	A_{8,i}&=\{0,&51t+h_1+i,&27t+h_2+2i,&6t+h_3+3i\},\\
	A_{9,i}&=\{0,&53t+k_1+i,&43t+k_2+2i,&6t+k_3+3i\},
	\end{array}
	\end{equation}
	Here $1\le i\le t-2$, and the values of $a_j,b_j,c_j,d_j,e_j,f_j,g_j,h_j,k_j$ for $1\le j\le3$ are given below.
	\begin{parameters}
	0 & $3$ & $5$ & $3$ & $3$ & $3$ & $2$ & $4$ & $4$ & $1$ & $4$ & $2$ & $2$ & $4$ & $2$ & $1$ & $5$ & $4$ & $3$ & $3$ & $3$ & $2$ & $4$ & $3$ & $1$ & $4$ & $2$ & $0$\\*
	1 & $5$ & $9$ & $2$ & $7$ & $4$ & $3$ & $7$ & $7$ & $1$ & $6$ & $3$ & $3$ & $10$ & $5$ & $2$ & $8$ & $6$ & $1$ & $9$ & $8$ & $3$ & $10$ & $6$ & $4$ & $11$ & $9$ & $2$\\
	2 & $9$ & $14$ & $3$ & $9$ & $5$ & $2$ & $11$ & $10$ & $1$ & $10$ & $6$ & $4$ & $14$ & $8$ & $2$ & $14$ & $11$ & $3$ & $11$ & $9$ & $4$ & $14$ & $9$ & $5$ & $14$ & $12$ & $3$\\
	3 & $11$ & $17$ & $2$ & $16$ & $8$ & $4$ & $19$ & $14$ & $3$ & $15$ & $7$ & $4$ & $21$ & $11$ & $2$ & $20$ & $16$ & $3$ & $16$ & $12$ & $3$ & $21$ & $12$ & $5$ & $22$ & $19$ & $4$\\
	4 & $16$ & $24$ & $3$ & $16$ & $8$ & $1$ & $26$ & $20$ & $5$ & $20$ & $9$ & $4$ & $26$ & $14$ & $3$ & $26$ & $21$ & $2$ & $20$ & $15$ & $5$ & $28$ & $16$ & $6$ & $27$ & $23$ & $7$\\
	5 & $17$ & $26$ & $3$ & $22$ & $10$ & $2$ & $31$ & $20$ & $1$ & $24$ & $11$ & $5$ & $31$ & $16$ & $4$ & $32$ & $25$ & $3$ & $25$ & $17$ & $6$ & $31$ & $19$ & $8$ & $33$ & $28$ & $7$\\
	6 & $20$ & $31$ & $2$ & $26$ & $13$ & $4$ & $35$ & $26$ & $3$ & $28$ & $12$ & $5$ & $36$ & $21$ & $4$ & $36$ & $30$ & $3$ & $30$ & $22$ & $7$ & $38$ & $23$ & $8$ & $39$ & $33$ & $6$\\
	7 & $24$ & $35$ & $2$ & $28$ & $14$ & $3$ & $41$ & $30$ & $4$ & $31$ & $13$ & $3$ & $44$ & $25$ & $7$ & $41$ & $34$ & $5$ & $32$ & $22$ & $7$ & $42$ & $25$ & $8$ & $44$ & $37$ & $6$\\*
	8 & $28$ & $40$ & $2$ & $34$ & $17$ & $4$ & $46$ & $31$ & $3$ & $37$ & $16$ & $6$ & $48$ & $26$ & $7$ & $51$ & $41$ & $5$ & $36$ & $25$ & $6$ & $49$ & $27$ & $8$ & $52$ & $44$ & $10$\\
	\end{parameters}
	The remaining $18+x$ base blocks are given in Appendix~\ref{app:remaining} under Lemma~\ref{lem:pack3}.
	
	We illustrate the verification for $x=0$. In this case $v=108t+7$ and $d=3t+1$. Put
	\[
	 \A_r=\{A_{r,i}:1\le i\le t-2\},\quad 1\le r\le9,\qquad
	 \A=\Bigl(\bigcup_{r=1}^9\A_r\Bigr)\cup\{C_1,\ldots,C_{18}\},
	\]
	where $C_1,\ldots,C_{18}$ are the remaining base blocks in the order given in Appendix~\ref{app:remaining}, read row by row. For a positive integer $j$, write
	\[
	 [u,w]_j=\{u+jh:h\in\Z,\ h\ge0,\ u+jh\le w\},
	\]
	omitting the subscript when $j=1$. In particular, $[u,w]_j=\varnothing$ if $u>w$.
	
	The positive differences from $\A_1,\ldots,\A_9$ are listed in Table~\ref{tab:progressions}. For example, subtracting $3+3i$ from $29t+3+i$ in $A_{1,i}$ gives $29t-2i$, which runs through $[27t+4,29t-2]_2$. Table~\ref{tab:extra} gives the positive differences from $C_1,\ldots,C_{18}$.
	
	For instance, the first three progressions of step $3$ together cover $[4,3t-3]$. The differences from the $C_\ell$ up to $3t+2$ are $1,2,3,3t-2,3t-1,3t,3t+2$, leaving only $3t+1$ in $[1,3t+2]$.
	
	\Needspace{10\baselineskip}
	\begingroup\fontsize{8.8}{10.5}\selectfont
	\setlength{\tabcolsep}{0pt}\renewcommand{\arraystretch}{1.09}
	\setlength{\LTpre}{10pt}
	\setlength{\LTcapwidth}{\linewidth}
	\captionsetup{justification=raggedright,singlelinecheck=false,labelsep=newline}
	\begin{longtable}{@{}*{2}{p{.15\linewidth}p{.20\linewidth}}p{.15\linewidth}p{.15\linewidth}@{}}
	\caption{Positive differences from the first $9t-18$ base blocks in Lemma~\ref{lem:pack3} for $x=0$.}\label{tab:progressions}\\
	\toprule\endfirsthead
	\multicolumn{6}{@{}l@{}}{\small\textbf{Table~\thetable} \textit{(continued)}}\\
	\toprule\endhead
	\pdmfoot{6}
	$\Delta A_{1,i}^+$ & $\Delta\A_{1}^+$ & $\Delta A_{2,i}^+$ & $\Delta\A_{2}^+$ & $\Delta A_{3,i}^+$ & $\Delta\A_{3}^+$\\*\midrule\noalign{\nobreak}
	$29t+i+3$ & $[29t+4,30t+1]$ & $35t+i+3$ & $[35t+4,36t+1]$ & $49t+i+4$ & $[49t+5,50t+2]$\\*
	$12t+i+2$ & $[12t+3,13t]$ & $20t-i$ & $[19t+2,20t-1]$ & $18t-i$ & $[17t+2,18t-1]$\\*
	$41t-i+2$ & $[40t+4,41t+1]$ & $15t-i+1$ & $[14t+3,15t]$ & $31t-i+3$ & $[30t+5,31t+2]$\\*
	$41t+2i+5$ & $[41t+7,43t+1]_2$ & $15t+2i+3$ & $[15t+5,17t-1]_2$ & $31t+2i+4$ & $[31t+6,33t]_2$\\*
	$29t-2i$ & $[27t+4,29t-2]_2$ & $35t-2i+1$ & $[33t+5,35t-1]_2$ & $49t-2i+3$ & $[47t+7,49t+1]_2$\\*
	$3i+3$ & $[6,3t-3]_3$ & $3i+2$ & $[5,3t-4]_3$ & $3i+1$ & $[4,3t-5]_3$\\
	\midrule
	$\Delta A_{4,i}^+$ & $\Delta\A_{4}^+$ & $\Delta A_{5,i}^+$ & $\Delta\A_{5}^+$ & $\Delta A_{6,i}^+$ & $\Delta\A_{6}^+$\\*\midrule\noalign{\nobreak}
	$38t+i+4$ & $[38t+5,39t+2]$ & $50t+i+4$ & $[50t+5,51t+2]$ & $52t+i+5$ & $[52t+6,53t+3]$\\*
	$23t-i+2$ & $[22t+4,23t+1]$ & $25t-i+2$ & $[24t+4,25t+1]$ & $11t-i+1$ & $[10t+3,11t]$\\*
	$12t-i$ & $[11t+2,12t-1]$ & $22t-i+1$ & $[21t+3,22t]$ & $38t-i+1$ & $[37t+3,38t]$\\*
	$15t+2i+2$ & $[15t+4,17t-2]_2$ & $25t+2i+2$ & $[25t+4,27t-2]_2$ & $41t+2i+4$ & $[41t+6,43t]_2$\\*
	$35t-2i+2$ & $[33t+6,35t]_2$ & $47t-2i+3$ & $[45t+7,47t+1]_2$ & $49t-2i+2$ & $[47t+6,49t]_2$\\*
	$3t+3i+2$ & $[3t+5,6t-4]_3$ & $3t+3i+1$ & $[3t+4,6t-5]_3$ & $3t+3i+3$ & $[3t+6,6t-3]_3$\\
	\midrule
	$\Delta A_{7,i}^+$ & $\Delta\A_{7}^+$ & $\Delta A_{8,i}^+$ & $\Delta\A_{8}^+$ & $\Delta A_{9,i}^+$ & $\Delta\A_{9}^+$\\*\midrule\noalign{\nobreak}
	$39t+i+3$ & $[39t+4,40t+1]$ & $51t+i+4$ & $[51t+5,52t+2]$ & $53t+i+4$ & $[53t+5,54t+2]$\\*
	$14t-i$ & $[13t+2,14t-1]$ & $24t-i+1$ & $[23t+3,24t]$ & $10t-i+2$ & $[9t+4,10t+1]$\\*
	$19t-i+1$ & $[18t+3,19t]$ & $21t-i+2$ & $[20t+4,21t+1]$ & $37t-i+2$ & $[36t+4,37t+1]$\\*
	$25t+2i+3$ & $[25t+5,27t-1]_2$ & $27t+2i+3$ & $[27t+5,29t-1]_2$ & $43t+2i+2$ & $[43t+4,45t-2]_2$\\*
	$33t-2i+1$ & $[31t+5,33t-1]_2$ & $45t-2i+3$ & $[43t+7,45t+1]_2$ & $47t-2i+4$ & $[45t+8,47t+2]_2$\\*
	$6t+3i+2$ & $[6t+5,9t-4]_3$ & $6t+3i+1$ & $[6t+4,9t-5]_3$ & $6t+3i$ & $[6t+3,9t-6]_3$\\
	\end{longtable}
	\endgroup
	\Needspace{6\baselineskip}
	\begingroup\fontsize{8.6}{10.4}\selectfont
	\setlength{\tabcolsep}{0pt}\renewcommand{\arraystretch}{1.12}
	\setlength{\LTpre}{10pt}
	\setlength{\LTcapwidth}{\linewidth}
	\captionsetup{justification=raggedright,singlelinecheck=false,labelsep=newline}
	\begin{longtable}{@{}p{.55\linewidth}p{.45\linewidth}@{}}
	\caption{Positive differences from the remaining $18$ base blocks in Lemma~\ref{lem:pack3} for $x=0$.}\label{tab:extra}\\
	\toprule\endfirsthead
	\multicolumn{2}{@{}l@{}}{\small\textbf{Table~\thetable} \textit{(continued)}}\\
	\toprule\endhead
	\pdmfoot{2}
	$\{1,38t+3,41t+3,38t+2,41t+2,3t\}$ & $\{2,45t+2,45t+5,45t,45t+3,3\}$\\*
	$\{3t-2,27t,38t+1,24t+2,35t+3,11t+1\}$ & $\{3t+2,30t+3,52t+4,27t+1,49t+2,22t+1\}$\\
	$\{6t-2,33t+1,47t+3,27t+3,41t+5,14t+2\}$ & $\{6t-1,35t+2,53t+4,29t+3,47t+5,18t+2\}$\\
	$\{6t,24t+1,49t+3,18t+1,43t+3,25t+2\}$ & $\{6t+1,15t+2,45t+4,9t+1,39t+3,30t+2\}$\\
	$\{9t-3,29t,54t+3,20t+3,45t+6,25t+3\}$ & $\{9t-2,40t+2,52t+3,31t+4,43t+5,12t+1\}$\\
	$\{9t-1,33t+2,50t+3,24t+3,41t+4,17t+1\}$ & $\{10t+2,30t+4,47t+4,20t+2,37t+2,17t\}$\\
	$\{12t,15t+3,50t+4,3t+3,38t+4,35t+1\}$ & $\{12t+2,33t+4,52t+5,21t+2,40t+3,19t+1\}$\\
	$\{13t+1,27t+2,49t+4,14t+1,36t+3,22t+2\}$ & $\{14t,23t+2,43t+2,9t+2,29t+2,20t\}$\\*
	$\{15t+1,18t,51t+3,3t-1,36t+2,33t+3\}$ & $\{20t+1,29t+1,51t+4,9t,31t+3,22t+3\}$\\
	\end{longtable}
	\endgroup
	\noindent Combining the two tables, we obtain
	\[
	 \Delta\A^+=[1,54t+3]\setminus\{3t+1,6t+2,9t+3\}.
	\]
	The other eight cases can be verified similarly. Taking both signs
	gives the required difference leave.
\end{proof}

\begin{lemma}\label{lem:pack5}
	For $v\equiv 11\pmod{12}$ and $v\ge 203$, there exists a $(v,4,1)$-PDP with difference leave
	$\{0,\pm d,\pm2d,\pm4d,\pm5d,\pm6d\}$ and positive difference leave $\{d,2d,4d,5d,6d\}$.
	Here $d=4$ for $203\le v\le 323$ and $d=1$ for $v=108t+12x+11$ with $t\ge 3$ and $0\le x\le8$.
\end{lemma}
\begin{proof}
	By Appendix~\ref{app:pdp5}, such a PDP exists for any $v\equiv 11\pmod{12}$ and $203\le v\le 323$.
	
	For $v\ge 335$, let $v=108t+12x+11$ with $t\ge 3$ and $0\le x\le8$.
	The required PDP contains $9t+x$ base blocks. The first $9t-27$
	base blocks are given as follows.
	\[
	\begin{array}{l@{\quad}l@{\quad}l@{\quad}l}
		\{0,&29t+a_1+i,&41t+a_2+2i,&a_3+3i\},\\
		\{0,&35t+b_1+i,&15t+b_2+2i,&b_3+3i\},\\
		\{0,&49t+c_1+i,&31t+c_2+2i,&c_3+3i\},\\
		\{0,&38t+d_1+i,&15t+d_2+2i,&3t+d_3+3i\},\\
		\{0,&50t+e_1+i,&25t+e_2+2i,&3t+e_3+3i\},\\
		\{0,&52t+f_1+i,&41t+f_2+2i,&3t+f_3+3i\},\\
		\{0,&39t+g_1+i,&25t+g_2+2i,&6t+g_3+3i\},\\
		\{0,&51t+h_1+i,&27t+h_2+2i,&6t+h_3+3i\},\\
		\{0,&53t+k_1+i,&43t+k_2+2i,&6t+k_3+3i\}.
	\end{array}
	\]
	Here $1\le i\le t-3$, and the values of
	$a_j,b_j,c_j,d_j,e_j,f_j,g_j,h_j,k_j$ for $1\le j\le3$
	are given below.
	
	\begin{parameters}
	0 & $4$ & $8$ & $6$ & $4$ & $4$ & $5$ & $6$ & $6$ & $4$ & $4$ & $3$ & $4$ & $6$ & $2$ & $0$ & $5$ & $3$ & $2$ & $5$ & $5$ & $4$ & $6$ & $5$ & $3$ & $6$ & $6$ & $5$\\*
	1 & $7$ & $13$ & $6$ & $7$ & $6$ & $5$ & $10$ & $11$ & $4$ & $8$ & $5$ & $5$ & $12$ & $9$ & $4$ & $10$ & $8$ & $3$ & $10$ & $8$ & $4$ & $12$ & $8$ & $5$ & $12$ & $10$ & $3$\\
	2 & $9$ & $16$ & $4$ & $11$ & $8$ & $6$ & $14$ & $13$ & $5$ & $13$ & $7$ & $5$ & $18$ & $11$ & $4$ & $15$ & $11$ & $3$ & $12$ & $10$ & $4$ & $17$ & $10$ & $2$ & $19$ & $16$ & $6$\\
	3 & $14$ & $23$ & $5$ & $17$ & $11$ & $7$ & $22$ & $18$ & $6$ & $18$ & $8$ & $5$ & $22$ & $15$ & $6$ & $25$ & $20$ & $4$ & $18$ & $14$ & $7$ & $22$ & $14$ & $6$ & $24$ & $21$ & $5$\\
	4 & $17$ & $25$ & $6$ & $18$ & $11$ & $4$ & $26$ & $22$ & $5$ & $21$ & $10$ & $6$ & $27$ & $14$ & $2$ & $27$ & $22$ & $7$ & $22$ & $17$ & $7$ & $28$ & $18$ & $9$ & $30$ & $26$ & $8$\\
	5 & $20$ & $32$ & $4$ & $24$ & $14$ & $6$ & $34$ & $26$ & $5$ & $27$ & $11$ & $6$ & $35$ & $21$ & $10$ & $37$ & $31$ & $5$ & $28$ & $20$ & $7$ & $36$ & $23$ & $11$ & $37$ & $32$ & $9$\\
	6 & $25$ & $37$ & $6$ & $27$ & $15$ & $4$ & $38$ & $27$ & $5$ & $30$ & $14$ & $8$ & $40$ & $21$ & $3$ & $41$ & $34$ & $7$ & $30$ & $22$ & $8$ & $40$ & $22$ & $7$ & $40$ & $34$ & $6$\\
	7 & $24$ & $36$ & $4$ & $31$ & $16$ & $6$ & $40$ & $29$ & $5$ & $33$ & $13$ & $5$ & $44$ & $23$ & $4$ & $45$ & $39$ & $9$ & $34$ & $26$ & $8$ & $46$ & $27$ & $12$ & $45$ & $39$ & $10$\\*
	8 & $30$ & $44$ & $5$ & $34$ & $17$ & $4$ & $48$ & $36$ & $6$ & $38$ & $18$ & $9$ & $49$ & $26$ & $7$ & $51$ & $41$ & $8$ & $40$ & $29$ & $11$ & $52$ & $30$ & $12$ & $52$ & $43$ & $7$\\
	\end{parameters}
	The remaining $27+x$ base blocks are listed in Appendix~\ref{app:remaining} under Lemma~\ref{lem:pack5}.
	The correctness of these PDPs can be verified by the same method as in the proof of Lemma~\ref{lem:pack3}.
\end{proof}

\begin{lemma}\label{lem:pack7}
	For $v\equiv 3\pmod{12}$ and $v\ge 207$, there exists a $(v,4,1)$-PDP with difference leave
	$\{0,\pm1,\pm2,\pm d,\pm(d+1),\pm(d+2),\pm(d+3),\pm(2d+3)\}$ and positive difference leave $\{1,2,d,d+1,d+2,d+3,2d+3\}$.
	Here $d=4$ for $207\le v\le 435$ and $d=3t+2$ for $v=108t+12x+15$ with $t\ge 4$ and $0\le x\le8$.
\end{lemma}

\begin{proof}
	By Appendix~\ref{app:pdp7}, such a PDP exists for any $v\equiv 3\pmod{12}$ and $207\le v\le 435$.
	
	For $v\ge 447$, let $v=108t+12x+15$ with $t\ge 4$ and $0\le x\le8$.
	The required PDP contains $9t+x$ base blocks. The first $9t-36$
	base blocks are given as follows.
	\[
	\begin{array}{l@{\quad}l@{\quad}l@{\quad}l}
		\{0,&29t+a_1+i,&41t+a_2+2i,&a_3+3i\},\\
		\{0,&35t+b_1+i,&15t+b_2+2i,&b_3+3i\},\\
		\{0,&49t+c_1+i,&31t+c_2+2i,&c_3+3i\},\\
		\{0,&38t+d_1+i,&15t+d_2+2i,&3t+d_3+3i\},\\
		\{0,&50t+e_1+i,&25t+e_2+2i,&3t+e_3+3i\},\\
		\{0,&52t+f_1+i,&41t+f_2+2i,&3t+f_3+3i\},\\
		\{0,&39t+g_1+i,&25t+g_2+2i,&6t+g_3+3i\},\\
		\{0,&51t+h_1+i,&27t+h_2+2i,&6t+h_3+3i\},\\
		\{0,&53t+k_1+i,&43t+k_2+2i,&6t+k_3+3i\}.
	\end{array}
	\]
	Here $1\le i\le t-4$, and the values of
	$a_j,b_j,c_j,d_j,e_j,f_j,g_j,h_j,k_j$ for $1\le j\le3$
	are given below.
	
	\begin{parameters}
	0 & $7$ & $10$ & $4$ & $5$ & $4$ & $3$ & $7$ & $7$ & $5$ & $6$ & $5$ & $5$ & $10$ & $6$ & $6$ & $7$ & $7$ & $4$ & $7$ & $9$ & $7$ & $8$ & $6$ & $5$ & $9$ & $10$ & $6$\\*
	1 & $9$ & $14$ & $6$ & $9$ & $5$ & $1$ & $13$ & $11$ & $5$ & $10$ & $6$ & $5$ & $15$ & $9$ & $7$ & $13$ & $13$ & $6$ & $10$ & $10$ & $6$ & $14$ & $10$ & $7$ & $14$ & $14$ & $5$\\
	2 & $14$ & $20$ & $7$ & $14$ & $10$ & $6$ & $19$ & $17$ & $8$ & $14$ & $9$ & $7$ & $18$ & $11$ & $5$ & $18$ & $17$ & $6$ & $15$ & $14$ & $7$ & $16$ & $12$ & $6$ & $22$ & $21$ & $8$\\
	3 & $15$ & $23$ & $5$ & $17$ & $11$ & $3$ & $23$ & $18$ & $4$ & $17$ & $8$ & $4$ & $25$ & $15$ & $5$ & $24$ & $20$ & $6$ & $19$ & $14$ & $6$ & $25$ & $15$ & $5$ & $26$ & $23$ & $7$\\
	4 & $18$ & $26$ & $3$ & $23$ & $14$ & $7$ & $28$ & $22$ & $5$ & $22$ & $11$ & $5$ & $30$ & $17$ & $7$ & $30$ & $25$ & $6$ & $25$ & $20$ & $10$ & $31$ & $18$ & $9$ & $34$ & $31$ & $8$\\
	5 & $21$ & $32$ & $4$ & $25$ & $14$ & $5$ & $37$ & $27$ & $6$ & $26$ & $13$ & $5$ & $38$ & $20$ & $7$ & $37$ & $31$ & $9$ & $29$ & $21$ & $9$ & $35$ & $22$ & $8$ & $38$ & $32$ & $10$\\
	6 & $24$ & $38$ & $6$ & $30$ & $19$ & $8$ & $41$ & $31$ & $7$ & $32$ & $14$ & $7$ & $40$ & $23$ & $5$ & $41$ & $35$ & $6$ & $31$ & $22$ & $7$ & $42$ & $25$ & $11$ & $43$ & $38$ & $9$\\
	7 & $28$ & $40$ & $4$ & $33$ & $17$ & $5$ & $44$ & $32$ & $6$ & $37$ & $16$ & $8$ & $47$ & $27$ & $7$ & $49$ & $39$ & $6$ & $37$ & $28$ & $12$ & $48$ & $27$ & $10$ & $50$ & $45$ & $11$\\*
	8 & $31$ & $48$ & $5$ & $36$ & $21$ & $9$ & $51$ & $38$ & $7$ & $40$ & $20$ & $10$ & $52$ & $29$ & $8$ & $53$ & $45$ & $12$ & $42$ & $30$ & $11$ & $52$ & $31$ & $13$ & $57$ & $48$ & $12$\\
	\end{parameters}
	The remaining $36+x$ base blocks are listed in Appendix~\ref{app:remaining} under Lemma~\ref{lem:pack7}.
	The correctness of these PDPs can be verified by the same method as in the proof of Lemma~\ref{lem:pack3}.
\end{proof}

\begin{lemma}\label{lem:pack10}
	For $v\equiv 9\pmod{12}$ and $v\ge 213$, there exists a $(v,4,1)$-PDP with difference leave
	$\{0,\pm d,\pm2d,\ldots,\pm10d\}$ and positive difference leave $\{d,2d,\ldots,10d\}$.
	Here $d=4$ for $213\le v\le 441$ and $d=3t+2$ for $v=108t+12x+21$ with $t\ge 4$ and $0\le x\le8$.
\end{lemma}
\begin{proof}
	By Appendix~\ref{app:pdp10}, such a PDP exists for any $v\equiv 9\pmod{12}$ and $213\le v\le 441$.
	
	For $v\ge 453$, let $v=108t+12x+21$ with $t\ge 4$ and $0\le x\le8$.
	The required PDP contains $9t+x$ base blocks. The first $9t-36$
	base blocks are given as follows.
	\[
	\begin{array}{l@{\quad}l@{\quad}l@{\quad}l}
		\{0,&29t+a_1+i,&41t+a_2+2i,&a_3+3i\},\\
		\{0,&35t+b_1+i,&15t+b_2+2i,&b_3+3i\},\\
		\{0,&49t+c_1+i,&31t+c_2+2i,&c_3+3i\},\\
		\{0,&38t+d_1+i,&15t+d_2+2i,&3t+d_3+3i\},\\
		\{0,&50t+e_1+i,&25t+e_2+2i,&3t+e_3+3i\},\\
		\{0,&52t+f_1+i,&41t+f_2+2i,&3t+f_3+3i\},\\
		\{0,&39t+g_1+i,&25t+g_2+2i,&6t+g_3+3i\},\\
		\{0,&51t+h_1+i,&27t+h_2+2i,&6t+h_3+3i\},\\
		\{0,&53t+k_1+i,&43t+k_2+2i,&6t+k_3+3i\}.
	\end{array}
	\]
	Here $1\le i\le t-4$, and the values of
	$a_j,b_j,c_j,d_j,e_j,f_j,g_j,h_j,k_j$ for $1\le j\le3$
	are given below.
	\begin{parameters}
	0 & $13$ & $24$ & $8$ & $16$ & $10$ & $7$ & $23$ & $24$ & $6$ & $14$ & $7$ & $4$ & $24$ & $11$ & $0$ & $18$ & $15$ & $2$ & $20$ & $16$ & $7$ & $22$ & $18$ & $12$ & $14$ & $11$ & $-1$\\*
	1 & $14$ & $24$ & $5$ & $17$ & $11$ & $7$ & $24$ & $23$ & $6$ & $18$ & $10$ & $7$ & $24$ & $11$ & $0$ & $24$ & $19$ & $5$ & $19$ & $16$ & $7$ & $25$ & $18$ & $9$ & $20$ & $17$ & $5$\\
	2 & $12$ & $22$ & $5$ & $19$ & $12$ & $7$ & $22$ & $20$ & $3$ & $13$ & $5$ & $4$ & $25$ & $12$ & $0$ & $21$ & $17$ & $5$ & $18$ & $15$ & $5$ & $25$ & $18$ & $12$ & $23$ & $20$ & $7$\\
	3 & $17$ & $26$ & $3$ & $21$ & $12$ & $5$ & $27$ & $22$ & $4$ & $21$ & $11$ & $6$ & $30$ & $16$ & $4$ & $29$ & $23$ & $5$ & $22$ & $17$ & $7$ & $29$ & $19$ & $9$ & $29$ & $25$ & $8$\\
	4 & $20$ & $31$ & $5$ & $23$ & $13$ & $4$ & $31$ & $24$ & $3$ & $25$ & $12$ & $5$ & $35$ & $21$ & $7$ & $33$ & $28$ & $6$ & $28$ & $22$ & $9$ & $35$ & $20$ & $8$ & $36$ & $32$ & $7$\\
	5 & $21$ & $32$ & $1$ & $27$ & $13$ & $3$ & $36$ & $26$ & $2$ & $27$ & $12$ & $4$ & $38$ & $20$ & $6$ & $38$ & $31$ & $5$ & $29$ & $19$ & $6$ & $37$ & $21$ & $7$ & $41$ & $35$ & $8$\\
	6 & $23$ & $39$ & $6$ & $32$ & $17$ & $7$ & $44$ & $33$ & $8$ & $35$ & $16$ & $9$ & $42$ & $24$ & $5$ & $46$ & $38$ & $7$ & $36$ & $27$ & $12$ & $44$ & $28$ & $14$ & $46$ & $41$ & $10$\\
	7 & $23$ & $38$ & $3$ & $34$ & $17$ & $7$ & $44$ & $34$ & $5$ & $33$ & $16$ & $9$ & $48$ & $24$ & $7$ & $48$ & $39$ & $8$ & $37$ & $27$ & $10$ & $47$ & $31$ & $17$ & $48$ & $43$ & $12$\\*
	8 & $23$ & $41$ & $6$ & $36$ & $18$ & $8$ & $47$ & $36$ & $7$ & $37$ & $17$ & $10$ & $47$ & $27$ & $5$ & $52$ & $44$ & $9$ & $36$ & $24$ & $9$ & $46$ & $30$ & $16$ & $55$ & $47$ & $14$\\
	\end{parameters}
	The remaining $36+x$ base blocks are listed in Appendix~\ref{app:remaining} under Lemma~\ref{lem:pack10}.
	The correctness of these PDPs can be verified by the same method as in the proof of Lemma~\ref{lem:pack3}.
\end{proof}

With the preceding constructions in hand, we are now in a position
to prove our main theorem.

\begin{proof}[Proof of Theorem~\ref{thm:main}]
	The zero column gives a $\PDM(4,1)$. For $v=3$, any two rows of
	a homogeneous $\PDM(3,3)$ would agree in exactly one position
	and hence differ by a transposition. This is impossible, since
	three permutations cannot have pairwise opposite signs.
	Thus Lemma~\ref{lem:pdm-asp} rules out a $\PDM(4,3)$.
	
	For odd $v$ with $5\le v\le201$, Wang and Chang~\cite[Theorem~2.10]{WangChang}
	proved that an $\operatorname{ASP}(3,v)$ exists if and only if
	$v\notin\{9,11\}$. By Lemma~\ref{lem:pdm-asp}, the same holds
	for a $\PDM(4,v)$.
	
	It remains to prove existence for odd $v>201$.
	The case $v\equiv1\pmod{12}$ follows from
	Theorem~\ref{thm:liu-one}.
	
	For $u\in\{5,7,21\}$, let $P_u$ denote a $\PDM(4,u)$,
	whose existence has been established above.
	
	If $v\equiv5\pmod{12}$, then $v\ge209$. Write $v=12n+5$
	with $n\ge17$. By Liu et al.~\cite[Theorem~1.6]{Liu}, there
	exist $n$ four-element sets whose positive differences partition
	$[3,6n+2]$. Translating each set to have minimum zero yields
	a $(v,4,1)$-PDP with positive difference leave $\{1,2\}$.
	Apply Lemma~\ref{lem:combine} with $H=P_5$.
	
	If $v\equiv7\pmod{12}$, then $v\ge211$. By
	Lemma~\ref{lem:pack3}, there exists a $(v,4,1)$-PDP with
	positive difference leave $d[1,3]$. Apply
	Lemma~\ref{lem:combine} with $H=dP_7$.
	
	If $v\equiv9\pmod{12}$, then $v\ge213$. By
	Lemma~\ref{lem:pack10}, there exists a $(v,4,1)$-PDP with
	positive difference leave $d[1,10]$. Apply
	Lemma~\ref{lem:combine} with $H=dP_{21}$.
	
	If $v\equiv11\pmod{12}$, then $v\ge203$. Apply
	Lemma~\ref{lem:irregular}(i) to the $(v,4,1)$-PDP in
	Lemma~\ref{lem:pack5}.
	
	Finally, if $v\equiv3\pmod{12}$, then $v\ge207$. Apply
	Lemma~\ref{lem:irregular}(ii) to the $(v,4,1)$-PDP in
	Lemma~\ref{lem:pack7}.
\end{proof}

\section{A proof of Laufer's conjecture on extremal perfect systems of difference sets}
\label{sec:extremal-psds}

For positive integers $m$ and $c$, an $(m,4,c)$-perfect system of
difference sets (briefly, an $(m,4,c)$-PSDS) is a collection of $m$
four-element subsets of the nonnegative integers whose positive
differences partition $[c,c+6m-1]$. The integer $c$ is called the
\emph{threshold}. Bermond, Kotzig and Turgeon~\cite{BKT1978} proved
that $m\ge 2c-1$. A system attaining this bound is called \emph{extremal}.

Laufer~\cite[p.~201]{Laufer1982} made the following conjecture
(see also Rogers~\cite[p.~289]{Rogers1994}).

\smallskip
\noindent\textbf{Laufer's Conjecture (1982).}\enspace
\emph{For every positive integer $c\ne 2$, there exists a
	$(2c-1,4,c)$-PSDS.}\par
\smallskip

Liu et al.~\cite{Liu} determined the existence spectra of
$(m,4,c)$-PSDSs for $c=1$ and $c=3$. For an arbitrary threshold $c$,
we determine the least number of blocks in such a system, denoted by $M_4(c)$.

\begin{theorem}\label{thm:psds-min}
	For every positive integer $c$,
	\[
	M_4(c)=
	\begin{cases}
		2c-1, & c\ne 2,\\
		5,    & c=2.
	\end{cases}
	\]
\end{theorem}

\begin{proof}
	The lower bound $M_4(c)\ge 2c-1$ is attained for $c=1$ by the
	single block $\{0,1,4,6\}$. Suppose that $c\ge 3$ and $c\notin\{5,6\}$.
	Put $v=2c-1$ and $J_v=[1-c,c-1]=\left[-\frac{v-1}{2},\frac{v-1}{2}\right]$. Since $v\notin\{3,9,11\}$,
	Theorem~\ref{thm:main} gives a $\PDM(4,v)$, say $P=(p_{ij})$.
	Applying Mathon's product construction~\cite[Theorem~10(i)]{Mathon}
	to $(a_1,a_2,a_3,a_4)=(0,1,4,6)$, we obtain the $v$ blocks
	\[
	B_j=\{va_i+p_{ij}:1\le i\le 4\},\qquad 1\le j\le v.
	\]
	For each $1\le r<s\le 4$, the differences $p_{sj}-p_{rj}$ run through
	$J_v$ exactly once as $j$ ranges from $1$ to $v$. Hence the corresponding
	differences in the blocks run through $v(a_s-a_r)+J_v$ exactly once.
	Since the six values of $a_s-a_r$ are precisely $1,\ldots,6$, the
	positive differences of the blocks partition the interval $\bigcup_{i=1}^{6}(iv+J_v)=[c,c+6v-1]$.
	Thus the $v$ blocks $B_1,\ldots,B_v$ form a $(v,4,c)$-PSDS,
	which yields $M_4(c)=2c-1$ for $c\notin\{2,5,6\}$.
	
	For $c=5$, the following nine blocks form a $(9,4,5)$-PSDS.
	\[
	\begin{array}{@{}lllll@{}}
		\{0,5,35,50\}, & \{0,6,32,54\}, & \{0,7,38,56\}, &
		\{0,8,36,55\}, & \{0,9,33,53\}, \\[2pt]
		\{0,10,39,52\}, & \{0,11,34,51\}, & \{0,12,37,58\}, &
		\{0,14,41,57\}.
	\end{array}
	\]
	
	For $c=6$, the following eleven blocks form an $(11,4,6)$-PSDS.
	\[
	\begin{array}{@{}llll@{}}
		\{0,6,44,61\}, & \{0,7,39,63\}, & \{0,8,41,62\}, & \{0,9,40,67\}, \\[2pt]
		\{0,10,46,69\}, & \{0,11,45,71\}, & \{0,12,42,64\}, & \{0,13,50,70\}, \\[2pt]
		\{0,14,49,65\}, & \{0,15,43,68\}, & \{0,18,47,66\}.
	\end{array}
	\]
	
	Finally, let $c=2$, so that $m\ge 3$. By translation, every block
	can be written as $\{0,a,b,d\}$ with $2\le a<b<d\le 6m+1$.
	For $m=3$ and $4$, enumerating all $816$ and $2\,024$ triples,
	respectively, yielded $183$ and $572$ distinct six-element sets
	of positive differences contained in $[2,6m+1]$.
	An exhaustive search found no partition of this interval into
	$m$ such sets in either case.
	The following five blocks form a $(5,4,2)$-PSDS.
	\[
	\begin{gathered}
		\{0,2,17,30\},\quad \{0,3,23,27\},\quad \{0,5,12,26\},\quad \{0,6,22,31\},\quad
		\{0,10,18,29\}.
	\end{gathered}
	\]
	Hence $M_4(2)=5$.
\end{proof}

For every positive integer $c\ne 2$, Theorem~\ref{thm:psds-min}
yields a $(2c-1,4,c)$-PSDS. This proves Laufer's conjecture.

\section{Concluding remarks}
\label{sec:concluding-remarks}

We have shown that, for a positive odd integer $v$, a $\PDM(4,v)$
exists if and only if $v\notin\{3,9,11\}$. By
Lemma~\ref{lem:pdm-asp}, this settles the existence part of
Question~2 posed by Kotzig and Laufer~\cite{KotzigLaufer} in 1978.
The key to the proof is to prescribe the difference leave of a perfect
difference packing so that a small matrix supplies exactly the missing
differences for every pair of rows. For the four families of packings
in Section~3, at most $21$ additional columns suffice, independently
of $v$. As an application, we have determined the minimum number of
blocks in an $(m,4,c)$-PSDS for every positive integer $c$, thereby
proving Laufer's conjecture~\cite{Laufer1982}.

A natural next step is to determine the full existence spectrum of
$(m,4,c)$-PSDSs. Liu et al.~\cite{Liu} settled the cases $c=1$ and
$c=3$. For $c=2$, does an $(m,4,2)$-PSDS exist for every $m\ge 5$?
For each fixed $c\ge 4$, a first step would be to establish the
existence of an $(m,4,c)$-PSDS for all sufficiently large $m$.

Perfect cyclic relative difference families provide another setting
in which the difference leave is prescribed. In a perfect
$(gh,h,4,1)$-CDF (see Chang and Miao~\cite{ChangMiao} for the
definition), the sets of positive differences of the base blocks
form a partition of $\{d\in\Z:1\le d<gh/2,\ g\nmid d\}$.
Combining direct constructions for small values of $h$ with recursive
constructions based on Theorem~\ref{thm:main} may help determine
the existence spectrum of these families.

\Needspace{10\baselineskip}
\appendix
\section{Remaining base blocks for Lemmas~\ref{lem:pack3}--\ref{lem:pack10}}\label{app:remaining}
\noindent\textbf{Lemma~\ref{lem:pack3}.}\quad $v=108t+12x+7$, $t\ge 2$, $0\le x\le 8$.
\begin{remainingblocks}
\blockcase{$v\equiv 7\pmod{12}$ and $x=0$}
$\{0,1,38t+3,41t+3\}$ & $\{0,2,45t+2,45t+5\}$ & $\{0,3t-2,27t,38t+1\}$\\*
$\{0,3t+2,30t+3,52t+4\}$ & $\{0,6t-2,33t+1,47t+3\}$ & $\{0,6t-1,35t+2,53t+4\}$\\
$\{0,6t,24t+1,49t+3\}$ & $\{0,6t+1,15t+2,45t+4\}$ & $\{0,9t-3,29t,54t+3\}$\\
$\{0,9t-2,40t+2,52t+3\}$ & $\{0,9t-1,33t+2,50t+3\}$ & $\{0,10t+2,30t+4,47t+4\}$\\
$\{0,12t,15t+3,50t+4\}$ & $\{0,12t+2,33t+4,52t+5\}$ & $\{0,13t+1,27t+2,49t+4\}$\\*
$\{0,14t,23t+2,43t+2\}$ & $\{0,15t+1,18t,51t+3\}$ & $\{0,20t+1,29t+1,51t+4\}$\\
\blockcase{$v\equiv 7\pmod{12}$ and $x=1$}
$\{0,1,31t+8,45t+10\}$ & $\{0,2,43t+6,43t+9\}$ & $\{0,3t-2,38t+5,53t+7\}$\\*
$\{0,3t-1,21t+2,39t+6\}$ & $\{0,3t,33t+5,53t+8\}$ & $\{0,3t+3,24t+6,53t+9\}$\\
$\{0,6t-2,31t+6,49t+6\}$ & $\{0,6t-1,24t+4,51t+10\}$ & $\{0,6t,35t+4,45t+7\}$\\
$\{0,6t+3,18t+6,53t+11\}$ & $\{0,6t+4,23t+5,41t+7\}$ & $\{0,9t-1,39t+5,49t+7\}$\\
$\{0,9t,30t+4,45t+8\}$ & $\{0,9t+1,38t+6,50t+10\}$ & $\{0,12t,18t+1,45t+6\}$\\
$\{0,12t+1,36t+6,51t+9\}$ & $\{0,14t+1,23t+3,53t+10\}$ & $\{0,15t+1,27t+3,50t+7\}$\\*
$\{0,22t+3,25t+5,47t+9\}$ &  & \\
\blockcase{$v\equiv 7\pmod{12}$ and $x=2$}
$\{0,1,36t+9,50t+11\}$ & $\{0,2,27t+8,45t+14\}$ & $\{0,3,25t+9,45t+13\}$\\*
$\{0,3t-2,18t+1,43t+9\}$ & $\{0,3t,33t+8,53t+13\}$ & $\{0,3t+2,43t+12,52t+13\}$\\
$\{0,3t+3,27t+9,41t+12\}$ & $\{0,3t+4,38t+10,52t+14\}$ & $\{0,6t-1,37t+9,47t+13\}$\\
$\{0,6t+1,35t+7,47t+12\}$ & $\{0,6t+4,12t+4,51t+13\}$ & $\{0,10t+2,31t+9,50t+14\}$\\
$\{0,10t+3,33t+9,45t+11\}$ & $\{0,11t+3,29t+7,54t+14\}$ & $\{0,12t+3,21t+5,51t+14\}$\\
$\{0,15t+5,24t+5,54t+15\}$ & $\{0,15t+6,18t+5,53t+14\}$ & $\{0,18t+2,24t+7,47t+11\}$\\*
$\{0,18t+3,33t+7,54t+13\}$ & $\{0,21t+4,27t+7,50t+12\}$ & \\
\blockcase{$v\equiv 7\pmod{12}$ and $x=3$}
$\{0,1,43t+19,49t+18\}$ & $\{0,2,27t+11,45t+20\}$ & $\{0,3,31t+14,43t+17\}$\\*
$\{0,4,35t+16,45t+21\}$ & $\{0,3t,23t+8,53t+20\}$ & $\{0,3t+2,24t+10,38t+15\}$\\
$\{0,3t+4,36t+16,53t+22\}$ & $\{0,6t,31t+12,45t+16\}$ & $\{0,6t+1,21t+9,39t+15\}$\\
$\{0,6t+3,35t+14,47t+18\}$ & $\{0,6t+4,19t+9,49t+19\}$ & $\{0,9t,40t+15,49t+16\}$\\
$\{0,9t+2,15t+7,54t+21\}$ & $\{0,9t+4,31t+13,52t+20\}$ & $\{0,10t+3,33t+13,51t+20\}$\\
$\{0,11t+4,29t+9,47t+19\}$ & $\{0,12t+5,29t+10,53t+21\}$ & $\{0,12t+6,27t+10,50t+19\}$\\*
$\{0,15t+5,18t+8,53t+19\}$ & $\{0,15t+6,25t+10,50t+21\}$ & $\{0,21t+10,24t+9,51t+21\}$\\
\blockcase{$v\equiv 7\pmod{12}$ and $x=4$}
$\{0,1,20t+9,45t+22\}$ & $\{0,2,27t+14,49t+25\}$ & $\{0,3,40t+22,43t+22\}$\\*
$\{0,5,31t+20,49t+26\}$ & $\{0,3t-2,36t+15,54t+26\}$ & $\{0,3t+4,41t+24,50t+26\}$\\
$\{0,6t-1,33t+15,53t+25\}$ & $\{0,6t,36t+16,51t+25\}$ & $\{0,6t+1,31t+16,37t+19\}$\\
$\{0,6t+4,27t+15,51t+27\}$ & $\{0,6t+5,29t+16,43t+21\}$ & $\{0,6t+6,23t+12,43t+23\}$\\
$\{0,6t+7,41t+22,53t+27\}$ & $\{0,9t+4,21t+10,50t+25\}$ & $\{0,9t+5,12t+7,39t+20\}$\\
$\{0,10t+5,31t+17,49t+24\}$ & $\{0,10t+6,25t+14,43t+24\}$ & $\{0,11t+5,14t+8,51t+26\}$\\
$\{0,11t+6,29t+14,47t+23\}$ & $\{0,12t+8,22t+12,47t+24\}$ & $\{0,14t+7,37t+20,54t+27\}$\\*
$\{0,15t+7,29t+13,53t+26\}$ &  & \\
\blockcase{$v\equiv 7\pmod{12}$ and $x=5$}
$\{0,1,30t+19,47t+29\}$ & $\{0,2,45t+25,45t+28\}$ & $\{0,3t-2,33t+18,50t+30\}$\\*
$\{0,3t,24t+12,43t+24\}$ & $\{0,3t+2,39t+24,54t+33\}$ & $\{0,3t+3,38t+22,41t+26\}$\\
$\{0,3t+5,33t+22,50t+31\}$ & $\{0,6t,33t+19,53t+31\}$ & $\{0,6t+1,27t+14,51t+30\}$\\
$\{0,6t+3,37t+23,49t+29\}$ & $\{0,6t+5,19t+13,36t+21\}$ & $\{0,6t+6,31t+21,53t+33\}$\\
$\{0,6t+7,9t+6,47t+30\}$ & $\{0,6t+8,35t+22,49t+31\}$ & $\{0,9t+5,31t+19,52t+30\}$\\
$\{0,10t+7,33t+20,43t+28\}$ & $\{0,11t+7,17t+11,52t+31\}$ & $\{0,12t+7,24t+15,53t+32\}$\\
$\{0,12t+9,27t+17,49t+30\}$ & $\{0,13t+9,37t+22,52t+32\}$ & $\{0,14t+8,24t+14,39t+25\}$\\*
$\{0,18t+11,27t+15,45t+27\}$ & $\{0,19t+11,29t+16,54t+32\}$ & \\
\blockcase{$v\equiv 7\pmod{12}$ and $x=6$}
$\{0,1,18t+14,53t+36\}$ & $\{0,2,25t+17,43t+32\}$ & $\{0,3,15t+13,45t+33\}$\\*
$\{0,4,25t+20,45t+35\}$ & $\{0,3t,33t+24,50t+34\}$ & $\{0,3t+2,36t+25,39t+30\}$\\
$\{0,3t+3,27t+19,50t+35\}$ & $\{0,3t+4,25t+21,54t+39\}$ & $\{0,6t,43t+28,49t+33\}$\\
$\{0,6t+1,31t+23,49t+32\}$ & $\{0,6t+3,39t+28,53t+38\}$ & $\{0,6t+6,31t+25,49t+35\}$\\
$\{0,6t+7,9t+6,36t+26\}$ & $\{0,9t+4,40t+30,54t+38\}$ & $\{0,9t+5,30t+23,45t+32\}$\\
$\{0,9t+7,21t+17,39t+29\}$ & $\{0,10t+6,35t+24,47t+33\}$ & $\{0,10t+7,30t+21,51t+36\}$\\
$\{0,11t+6,38t+27,49t+34\}$ & $\{0,11t+8,31t+24,51t+37\}$ & $\{0,12t+7,18t+11,53t+37\}$\\*
$\{0,12t+8,18t+16,53t+39\}$ & $\{0,12t+11,27t+23,51t+38\}$ & $\{0,15t+11,29t+20,50t+36\}$\\
\blockcase{$v\equiv 7\pmod{12}$ and $x=7$}
$\{0,1,11t+9,36t+31\}$ & $\{0,2,35t+27,41t+35\}$ & $\{0,3,27t+25,45t+37\}$\\*
$\{0,4,31t+30,45t+40\}$ & $\{0,3t-1,36t+29,53t+40\}$ & $\{0,3t+3,33t+27,43t+34\}$\\
$\{0,3t+4,25t+23,50t+43\}$ & $\{0,3t+5,41t+34,52t+41\}$ & $\{0,3t+7,25t+25,50t+44\}$\\
$\{0,6t,36t+27,49t+37\}$ & $\{0,6t+3,24t+18,53t+41\}$ & $\{0,6t+4,19t+15,49t+40\}$\\
$\{0,6t+5,9t+5,49t+38\}$ & $\{0,6t+7,31t+28,49t+39\}$ & $\{0,9t+4,27t+20,54t+43\}$\\
$\{0,9t+6,39t+32,54t+44\}$ & $\{0,9t+7,21t+18,45t+35\}$ & $\{0,10t+8,30t+23,50t+40\}$\\
$\{0,11t+10,40t+34,54t+45\}$ & $\{0,11t+11,31t+27,49t+41\}$ & $\{0,14t+12,20t+18,53t+43\}$\\
$\{0,15t+11,18t+13,39t+30\}$ & $\{0,15t+13,36t+32,53t+44\}$ & $\{0,15t+14,27t+24,50t+42\}$\\*
$\{0,20t+14,29t+22,53t+42\}$ &  & \\
\blockcase{$v\equiv 7\pmod{12}$ and $x=8$}
$\{0,1,6t+6,35t+34\}$ & $\{0,2,14t+14,45t+43\}$ & $\{0,3,33t+33,47t+46\}$\\*
$\{0,4,31t+32,43t+43\}$ & $\{0,3t-1,40t+36,43t+38\}$ & $\{0,3t,33t+29,50t+45\}$\\
$\{0,3t+3,27t+26,52t+49\}$ & $\{0,3t+4,43t+42,53t+52\}$ & $\{0,3t+5,41t+41,50t+46\}$\\
$\{0,3t+6,25t+26,43t+41\}$ & $\{0,3t+7,43t+44,52t+50\}$ & $\{0,6t+3,33t+31,47t+42\}$\\
$\{0,6t+7,33t+32,51t+49\}$ & $\{0,6t+8,41t+38,47t+48\}$ & $\{0,9t+7,20t+18,29t+26\}$\\
$\{0,10t+9,27t+23,49t+45\}$ & $\{0,10t+11,31t+30,53t+51\}$ & $\{0,12t+12,23t+22,47t+44\}$\\
$\{0,13t+11,31t+31,51t+48\}$ & $\{0,13t+12,25t+22,50t+47\}$ & $\{0,15t+13,30t+27,51t+47\}$\\
$\{0,15t+15,37t+34,52t+51\}$ & $\{0,15t+16,25t+24,45t+44\}$ & $\{0,17t+15,35t+31,53t+50\}$\\*
$\{0,18t+18,27t+27,54t+51\}$ & $\{0,23t+21,29t+25,52t+48\}$ & \\
\end{remainingblocks}

\par\medskip
\Needspace{6\baselineskip}
\noindent\textbf{Lemma~\ref{lem:pack5}.}\quad $v=108t+12x+11$, $t\ge 3$, $0\le x\le 8$.
\begin{remainingblocks}
\blockcase{$v\equiv 11\pmod{12}$ and $x=0$}
$\{0,3,31t+6,45t+6\}$ & $\{0,3t-2,27t+1,54t+4\}$ & $\{0,3t,30t+2,52t+5\}$\\*
$\{0,3t+1,20t+1,38t+3\}$ & $\{0,3t+2,24t+4,39t+5\}$ & $\{0,3t+4,41t+8,50t+5\}$\\
$\{0,6t-6,27t-2,51t+4\}$ & $\{0,6t-4,43t-1,49t+3\}$ & $\{0,6t-3,31t+2,51t+5\}$\\
$\{0,6t-2,35t-1,45t+2\}$ & $\{0,6t-1,21t+3,36t+2\}$ & $\{0,6t,43t+1,49t+6\}$\\
$\{0,6t+1,41t+2,53t+4\}$ & $\{0,6t+2,35t,45t+4\}$ & $\{0,6t+3,23t+2,47t+7\}$\\
$\{0,9t-2,40t+3,49t+2\}$ & $\{0,9t,27t,54t+5\}$ & $\{0,9t+1,33t+2,52t+4\}$\\
$\{0,10t,33t+1,53t+5\}$ & $\{0,10t+1,29t+2,49t+4\}$ & $\{0,10t+2,41t+6,53t+6\}$\\
$\{0,12t-1,29t,41t+3\}$ & $\{0,12t+4,15t+3,50t+6\}$ & $\{0,13t+2,35t+4,50t+4\}$\\*
$\{0,14t+1,23t+3,47t+5\}$ & $\{0,15t+2,33t+3,53t+3\}$ & $\{0,17t+2,29t+3,47t+6\}$\\
\blockcase{$v\equiv 11\pmod{12}$ and $x=1$}
$\{0,3,36t+8,45t+11\}$ & $\{0,3t-1,15t+4,50t+10\}$ & $\{0,3t+1,14t+3,53t+10\}$\\*
$\{0,3t+3,25t+8,50t+11\}$ & $\{0,3t+4,38t+6,41t+11\}$ & $\{0,6t-3,35t+4,47t+10\}$\\
$\{0,6t-2,37t+7,49t+7\}$ & $\{0,6t,31t+7,49t+10\}$ & $\{0,6t+1,9t+1,47t+9\}$\\
$\{0,6t+2,31t+8,49t+8\}$ & $\{0,6t+3,27t+6,45t+12\}$ & $\{0,6t+4,41t+9,51t+11\}$\\
$\{0,6t+5,31t+10,49t+9\}$ & $\{0,9t-3,40t+8,49t+6\}$ & $\{0,9t-1,29t+4,52t+10\}$\\
$\{0,9t,29t+1,54t+10\}$ & $\{0,9t+4,30t+8,45t+13\}$ & $\{0,10t+3,25t+4,45t+6\}$\\
$\{0,10t+4,39t+10,53t+12\}$ & $\{0,12t+2,35t+7,53t+9\}$ & $\{0,12t+3,30t+7,45t+9\}$\\
$\{0,12t+4,24t+5,51t+10\}$ & $\{0,15t+3,18t+5,54t+11\}$ & $\{0,15t+6,33t+7,53t+11\}$\\
$\{0,17t+1,30t+5,53t+8\}$ & $\{0,20t+3,29t+5,50t+12\}$ & $\{0,21t+5,27t+4,50t+8\}$\\*
$\{0,21t+6,24t+4,51t+12\}$ &  & \\
\blockcase{$v\equiv 11\pmod{12}$ and $x=2$}
$\{0,3,31t+13,45t+17\}$ & $\{0,3t-2,43t+12,53t+16\}$ & $\{0,3t-1,27t+7,36t+11\}$\\*
$\{0,3t,15t+6,53t+14\}$ & $\{0,3t+3,38t+11,41t+16\}$ & $\{0,3t+4,25t+11,43t+17\}$\\
$\{0,6t-3,43t+7,49t+13\}$ & $\{0,6t-2,31t+8,51t+16\}$ & $\{0,6t-1,29t+5,49t+14\}$\\
$\{0,6t,31t+9,49t+11\}$ & $\{0,6t+1,21t+8,51t+17\}$ & $\{0,6t+2,24t+9,53t+18\}$\\
$\{0,6t+3,31t+11,49t+12\}$ & $\{0,6t+4,33t+10,53t+17\}$ & $\{0,9t-4,29t+6,52t+15\}$\\
$\{0,9t-2,40t+10,49t+9\}$ & $\{0,9t,36t+9,50t+12\}$ & $\{0,9t+1,20t+5,38t+9\}$\\
$\{0,9t+2,36t+12,54t+17\}$ & $\{0,9t+3,38t+10,50t+17\}$ & $\{0,9t+5,21t+9,39t+12\}$\\
$\{0,10t+3,35t+10,50t+15\}$ & $\{0,10t+5,43t+13,53t+19\}$ & $\{0,12t+3,15t+4,45t+12\}$\\
$\{0,12t+5,24t+7,47t+14\}$ & $\{0,14t+2,36t+10,53t+13\}$ & $\{0,15t+2,35t+5,50t+13\}$\\*
$\{0,15t+3,35t+7,53t+15\}$ & $\{0,20t+6,23t+8,50t+16\}$ & \\
\blockcase{$v\equiv 11\pmod{12}$ and $x=3$}
$\{0,3,25t+11,47t+21\}$ & $\{0,7,25t+14,47t+23\}$ & $\{0,3t-1,38t+16,52t+21\}$\\*
$\{0,3t,40t+18,43t+20\}$ & $\{0,3t+1,27t+10,52t+22\}$ & $\{0,3t+3,23t+10,52t+23\}$\\
$\{0,3t+4,43t+21,52t+20\}$ & $\{0,3t+5,38t+17,41t+23\}$ & $\{0,6t-2,37t+16,47t+19\}$\\
$\{0,6t-1,31t+14,49t+18\}$ & $\{0,6t+2,33t+15,45t+18\}$ & $\{0,6t+6,31t+16,51t+22\}$\\
$\{0,6t+7,35t+16,47t+25\}$ & $\{0,9t,29t+10,54t+23\}$ & $\{0,9t+1,15t+6,50t+20\}$\\
$\{0,9t+2,31t+13,45t+17\}$ & $\{0,9t+3,15t+4,30t+13\}$ & $\{0,9t+4,18t+9,45t+20\}$\\
$\{0,10t+5,43t+16,53t+23\}$ & $\{0,10t+6,30t+14,45t+19\}$ & $\{0,11t+5,40t+19,52t+25\}$\\
$\{0,12t+4,31t+12,51t+21\}$ & $\{0,12t+5,18t+8,47t+20\}$ & $\{0,12t+7,18t+7,45t+21\}$\\
$\{0,12t+8,37t+17,52t+24\}$ & $\{0,14t+6,36t+18,53t+24\}$ & $\{0,15t+11,33t+17,50t+21\}$\\*
$\{0,18t+5,33t+13,54t+22\}$ & $\{0,19t+7,29t+11,50t+22\}$ & $\{0,21t+8,27t+12,51t+20\}$\\
\blockcase{$v\equiv 11\pmod{12}$ and $x=4$}
$\{0,3,29t+17,49t+24\}$ & $\{0,3t-2,38t+16,53t+25\}$ & $\{0,3t-1,33t+18,50t+24\}$\\*
$\{0,3t,41t+20,53t+26\}$ & $\{0,3t+1,23t+12,43t+21\}$ & $\{0,3t+2,27t+16,39t+21\}$\\
$\{0,3t+3,38t+17,52t+26\}$ & $\{0,3t+4,38t+19,41t+25\}$ & $\{0,3t+7,41t+22,52t+27\}$\\
$\{0,6t-4,27t+10,49t+22\}$ & $\{0,6t-1,45t+19,51t+28\}$ & $\{0,6t+1,33t+19,51t+26\}$\\
$\{0,6t+2,21t+12,35t+17\}$ & $\{0,6t+3,35t+16,47t+24\}$ & $\{0,6t+4,24t+10,45t+23\}$\\
$\{0,6t+5,31t+20,49t+25\}$ & $\{0,6t+6,31t+19,51t+27\}$ & $\{0,6t+7,39t+22,53t+29\}$\\
$\{0,6t+8,31t+22,49t+26\}$ & $\{0,9t+1,29t+11,54t+28\}$ & $\{0,9t+2,27t+12,38t+18\}$\\
$\{0,9t+5,18t+8,36t+20\}$ & $\{0,9t+6,24t+13,45t+22\}$ & $\{0,10t+4,40t+21,53t+28\}$\\
$\{0,10t+5,41t+23,53t+27\}$ & $\{0,10t+6,24t+12,51t+25\}$ & $\{0,10t+7,31t+17,53t+30\}$\\
$\{0,12t+7,30t+16,45t+24\}$ & $\{0,14t+8,27t+14,50t+25\}$ & $\{0,15t+11,24t+15,45t+26\}$\\*
$\{0,18t+11,24t+11,54t+29\}$ &  & \\
\blockcase{$v\equiv 11\pmod{12}$ and $x=5$}
$\{0,3,24t+16,39t+28\}$ & $\{0,3t-2,30t+21,50t+34\}$ & $\{0,3t-1,40t+27,43t+27\}$\\*
$\{0,3t+3,25t+19,52t+35\}$ & $\{0,3t+4,30t+23,52t+37\}$ & $\{0,3t+5,40t+30,52t+36\}$\\
$\{0,3t+6,41t+32,50t+33\}$ & $\{0,3t+10,25t+21,50t+35\}$ & $\{0,6t-1,35t+18,47t+30\}$\\
$\{0,6t,37t+24,47t+29\}$ & $\{0,6t+2,18t+11,49t+34\}$ & $\{0,6t+4,37t+26,51t+34\}$\\
$\{0,6t+5,9t+7,45t+32\}$ & $\{0,6t+6,35t+22,41t+30\}$ & $\{0,6t+7,41t+28,51t+35\}$\\
$\{0,6t+9,31t+25,53t+37\}$ & $\{0,6t+11,31t+26,51t+36\}$ & $\{0,9t+3,31t+21,49t+29\}$\\
$\{0,9t+4,18t+10,45t+27\}$ & $\{0,10t+6,25t+20,47t+33\}$ & $\{0,10t+8,39t+26,53t+36\}$\\
$\{0,11t+6,33t+23,54t+35\}$ & $\{0,11t+7,33t+22,47t+31\}$ & $\{0,12t+5,37t+23,52t+34\}$\\
$\{0,12t+8,21t+13,36t+22\}$ & $\{0,12t+11,29t+20,47t+34\}$ & $\{0,13t+10,25t+17,43t+30\}$\\
$\{0,15t+8,35t+20,53t+35\}$ & $\{0,15t+10,27t+20,45t+29\}$ & $\{0,17t+7,20t+14,50t+32\}$\\*
$\{0,17t+10,20t+11,47t+32\}$ & $\{0,18t+12,24t+15,51t+33\}$ & \\
\blockcase{$v\equiv 11\pmod{12}$ and $x=6$}
$\{0,3,36t+28,49t+38\}$ & $\{0,3t-2,27t+18,50t+36\}$ & $\{0,3t-1,40t+28,43t+30\}$\\*
$\{0,3t,9t+6,33t+24\}$ & $\{0,3t+1,17t+13,53t+40\}$ & $\{0,3t+3,25t+21,50t+40\}$\\
$\{0,3t+4,24t+19,36t+29\}$ & $\{0,3t+5,43t+37,52t+39\}$ & $\{0,3t+7,38t+29,41t+37\}$\\
$\{0,6t-3,27t+17,51t+38\}$ & $\{0,6t,29t+20,49t+33\}$ & $\{0,6t+1,37t+28,47t+36\}$\\
$\{0,6t+2,35t+23,45t+32\}$ & $\{0,6t+3,31t+23,49t+37\}$ & $\{0,6t+4,45t+33,51t+40\}$\\
$\{0,9t,45t+30,54t+38\}$ & $\{0,9t+1,29t+18,54t+40\}$ & $\{0,9t+3,38t+28,49t+36\}$\\
$\{0,9t+4,40t+30,54t+41\}$ & $\{0,9t+5,38t+27,52t+40\}$ & $\{0,10t+6,31t+24,41t+31\}$\\
$\{0,11t+7,31t+22,52t+41\}$ & $\{0,12t+6,33t+23,53t+39\}$ & $\{0,12t+7,27t+20,47t+34\}$\\
$\{0,12t+8,18t+16,45t+35\}$ & $\{0,12t+9,29t+19,52t+38\}$ & $\{0,12t+11,30t+23,51t+39\}$\\
$\{0,12t+12,27t+23,45t+34\}$ & $\{0,14t+8,29t+23,43t+32\}$ & $\{0,14t+10,23t+17,41t+32\}$\\*
$\{0,15t+12,35t+24,50t+38\}$ & $\{0,17t+11,23t+16,50t+37\}$ & $\{0,18t+13,35t+25,54t+39\}$\\
\blockcase{$v\equiv 11\pmod{12}$ and $x=7$}
$\{0,3,31t+29,41t+35\}$ & $\{0,3t-1,15t+10,50t+39\}$ & $\{0,3t+1,21t+15,43t+34\}$\\*
$\{0,3t+2,9t+6,30t+26\}$ & $\{0,3t+3,24t+20,39t+33\}$ & $\{0,3t+4,40t+34,50t+41\}$\\
$\{0,3t+5,38t+32,50t+44\}$ & $\{0,3t+6,41t+37,52t+44\}$ & $\{0,3t+9,41t+39,52t+45\}$\\
$\{0,6t-2,31t+24,49t+35\}$ & $\{0,6t-1,37t+29,49t+37\}$ & $\{0,6t+1,43t+32,49t+40\}$\\
$\{0,6t+2,45t+34,51t+46\}$ & $\{0,6t+3,31t+27,49t+39\}$ & $\{0,6t+6,33t+25,51t+43\}$\\
$\{0,6t+7,33t+29,51t+42\}$ & $\{0,6t+9,36t+31,51t+45\}$ & $\{0,6t+10,35t+30,53t+45\}$\\
$\{0,9t+2,36t+29,50t+38\}$ & $\{0,9t+4,31t+25,54t+46\}$ & $\{0,9t+5,33t+26,54t+44\}$\\
$\{0,9t+7,20t+16,50t+40\}$ & $\{0,10t+8,30t+25,43t+35\}$ & $\{0,11t+8,33t+30,50t+42\}$\\
$\{0,11t+10,14t+10,38t+33\}$ & $\{0,12t+9,33t+28,53t+43\}$ & $\{0,14t+11,29t+22,54t+43\}$\\
$\{0,14t+12,23t+20,45t+40\}$ & $\{0,15t+12,33t+32,50t+43\}$ & $\{0,15t+16,29t+24,54t+47\}$\\
$\{0,17t+13,29t+23,54t+45\}$ & $\{0,18t+16,35t+25,53t+44\}$ & $\{0,18t+17,24t+22,45t+38\}$\\*
$\{0,21t+21,24t+19,51t+44\}$ &  & \\
\blockcase{$v\equiv 11\pmod{12}$ and $x=8$}
$\{0,3,39t+39,45t+47\}$ & $\{0,3t-1,27t+24,50t+46\}$ & $\{0,3t,33t+32,54t+50\}$\\*
$\{0,3t+1,15t+14,50t+47\}$ & $\{0,3t+2,18t+19,30t+31\}$ & $\{0,3t+3,17t+14,50t+48\}$\\
$\{0,3t+4,27t+28,36t+33\}$ & $\{0,3t+5,12t+14,33t+33\}$ & $\{0,3t+6,38t+35,41t+44\}$\\
$\{0,3t+7,25t+26,50t+49\}$ & $\{0,3t+8,25t+29,52t+51\}$ & $\{0,6t+1,29t+25,49t+45\}$\\
$\{0,6t+2,45t+39,51t+51\}$ & $\{0,6t+3,9t+1,49t+42\}$ & $\{0,6t+4,24t+22,51t+47\}$\\
$\{0,6t+5,29t+28,49t+47\}$ & $\{0,6t+6,31t+33,49t+46\}$ & $\{0,6t+7,36t+37,45t+45\}$\\
$\{0,6t+9,41t+39,51t+49\}$ & $\{0,6t+11,31t+36,49t+48\}$ & $\{0,9t+4,40t+38,49t+44\}$\\
$\{0,9t+7,27t+27,45t+41\}$ & $\{0,9t+10,29t+27,47t+44\}$ & $\{0,9t+11,31t+31,45t+46\}$\\
$\{0,10t+9,41t+41,53t+50\}$ & $\{0,10t+11,30t+29,45t+42\}$ & $\{0,10t+12,29t+30,51t+52\}$\\
$\{0,11t+10,40t+39,54t+53\}$ & $\{0,12t+10,39t+40,53t+52\}$ & $\{0,13t+12,36t+32,51t+48\}$\\
$\{0,14t+13,27t+26,52t+50\}$ & $\{0,15t+18,36t+38,53t+51\}$ & $\{0,18t+15,29t+26,53t+49\}$\\*
$\{0,18t+16,33t+31,54t+52\}$ & $\{0,19t+19,31t+30,54t+51\}$ & \\
\end{remainingblocks}

\par\medskip
\Needspace{6\baselineskip}
\noindent\textbf{Lemma~\ref{lem:pack7}.}\quad $v=108t+12x+15$, $t\ge 4$, $0\le x\le 8$.
\begin{remainingblocks}
\blockcase{$v\equiv 3\pmod{12}$ and $x=0$}
$\{0,3,36t+6,47t+8\}$ & $\{0,4,43t+8,49t+7\}$ & $\{0,5,31t+7,45t+10\}$\\*
$\{0,3t-6,43t+3,53t+4\}$ & $\{0,3t-5,30t+4,33t\}$ & $\{0,3t-3,36t+4,53t+6\}$\\
$\{0,3t-2,23t+1,43t+5\}$ & $\{0,3t-1,36t+7,53t+7\}$ & $\{0,3t,6t+1,43t+6\}$\\
$\{0,6t-5,43t+1,49t+5\}$ & $\{0,6t-4,33t+2,47t+6\}$ & $\{0,6t-3,31t+4,49t+4\}$\\
$\{0,6t-2,31t+3,53t+5\}$ & $\{0,6t+2,27t+4,45t+6\}$ & $\{0,6t+3,35t+5,45t+8\}$\\
$\{0,6t+5,29t+7,51t+8\}$ & $\{0,6t+6,23t+5,45t+9\}$ & $\{0,9t-4,33t+1,52t+5\}$\\
$\{0,9t-3,36t+2,49t+2\}$ & $\{0,9t-2,36t+5,50t+4\}$ & $\{0,9t,33t+6,54t+7\}$\\
$\{0,9t+1,15t+1,33t+5\}$ & $\{0,9t+2,40t+8,54t+6\}$ & $\{0,10t-1,27t,51t+7\}$\\
$\{0,10t,33t+4,47t+4\}$ & $\{0,10t+2,21t+3,50t+6\}$ & $\{0,11t,35t+2,50t+7\}$\\
$\{0,11t+3,31t+5,49t+6\}$ & $\{0,12t+1,29t+4,41t+7\}$ & $\{0,12t+2,29t,47t+3\}$\\
$\{0,13t+1,27t+3,52t+7\}$ & $\{0,14t+1,33t+3,52t+6\}$ & $\{0,15t+2,27t+2,50t+5\}$\\*
$\{0,15t+3,35t+4,53t+9\}$ & $\{0,15t+4,24t+3,53t+8\}$ & $\{0,22t,25t+6,47t+9\}$\\
\blockcase{$v\equiv 3\pmod{12}$ and $x=1$}
$\{0,3,33t+11,47t+11\}$ & $\{0,5,27t+8,45t+14\}$ & $\{0,6,27t+10,45t+13\}$\\*
$\{0,3t-5,36t+7,53t+10\}$ & $\{0,3t-4,33t+5,50t+10\}$ & $\{0,3t-3,40t+7,43t+8\}$\\
$\{0,3t-2,27t+7,41t+8\}$ & $\{0,3t-1,36t+9,53t+11\}$ & $\{0,3t,38t+8,53t+14\}$\\
$\{0,3t+6,41t+13,52t+13\}$ & $\{0,6t-4,35t+5,47t+10\}$ & $\{0,6t-3,29t+3,49t+9\}$\\
$\{0,6t-2,31t+6,49t+11\}$ & $\{0,6t-1,37t+9,49t+10\}$ & $\{0,6t,29t+7,41t+9\}$\\
$\{0,6t+1,33t+7,47t+13\}$ & $\{0,6t+3,20t+5,51t+14\}$ & $\{0,6t+5,23t+5,45t+12\}$\\
$\{0,6t+6,27t+9,49t+13\}$ & $\{0,9t-4,45t+8,54t+11\}$ & $\{0,9t-3,33t+4,52t+11\}$\\
$\{0,9t-2,40t+9,49t+8\}$ & $\{0,9t,24t+5,47t+9\}$ & $\{0,9t+2,15t+4,45t+10\}$\\
$\{0,10t,24t+4,43t+9\}$ & $\{0,10t+2,21t+4,51t+12\}$ & $\{0,10t+3,31t+8,49t+12\}$\\
$\{0,11t+3,20t+4,50t+11\}$ & $\{0,12t+4,25t+7,52t+12\}$ & $\{0,13t+2,19t+6,54t+13\}$\\
$\{0,14t+3,31t+7,53t+13\}$ & $\{0,14t+5,24t+6,43t+10\}$ & $\{0,14t+7,17t-1,50t+13\}$\\
$\{0,17t+1,29t+4,53t+12\}$ & $\{0,18t+2,29t+6,54t+12\}$ & $\{0,18t+7,29t+8,51t+13\}$\\*
$\{0,22t+2,25t+9,47t+12\}$ &  & \\
\blockcase{$v\equiv 3\pmod{12}$ and $x=2$}
$\{0,3,29t+10,47t+18\}$ & $\{0,4,11t+5,41t+17\}$ & $\{0,5,27t+13,45t+17\}$\\*
$\{0,6,27t+11,45t+20\}$ & $\{0,7,43t+21,49t+18\}$ & $\{0,8,31t+17,45t+18\}$\\
$\{0,3t-3,39t+12,52t+16\}$ & $\{0,3t-2,24t+4,39t+14\}$ & $\{0,3t-1,9t+4,27t+7\}$\\
$\{0,3t,25t+8,52t+17\}$ & $\{0,3t+1,43t+16,52t+13\}$ & $\{0,3t+6,38t+13,41t+20\}$\\
$\{0,6t-4,31t+10,51t+15\}$ & $\{0,6t-2,33t+10,43t+11\}$ & $\{0,6t-1,39t+13,53t+15\}$\\
$\{0,6t,31t+12,51t+16\}$ & $\{0,6t+1,35t+13,49t+16\}$ & $\{0,6t+2,12t+5,39t+15\}$\\
$\{0,6t+4,21t+8,41t+16\}$ & $\{0,6t+6,41t+14,53t+20\}$ & $\{0,6t+8,29t+14,53t+21\}$\\
$\{0,9t-2,33t+8,52t+15\}$ & $\{0,9t-1,40t+13,49t+13\}$ & $\{0,9t+1,40t+12,52t+14\}$\\
$\{0,9t+2,29t+8,50t+17\}$ & $\{0,9t+3,33t+12,45t+15\}$ & $\{0,10t+2,25t+11,50t+18\}$\\
$\{0,10t+3,41t+18,53t+22\}$ & $\{0,11t+3,25t+10,47t+17\}$ & $\{0,13t+3,24t+5,49t+14\}$\\
$\{0,14t+6,29t+13,52t+18\}$ & $\{0,15t+5,29t+9,50t+16\}$ & $\{0,15t+6,29t+11,53t+17\}$\\
$\{0,15t+8,37t+14,54t+19\}$ & $\{0,17t+3,35t+10,53t+16\}$ & $\{0,18t+2,29t+6,49t+15\}$\\*
$\{0,18t+5,35t+9,53t+19\}$ & $\{0,20t+7,30t+11,53t+18\}$ & \\
\blockcase{$v\equiv 3\pmod{12}$ and $x=3$}
$\{0,3,39t+18,45t+24\}$ & $\{0,4,29t+14,43t+23\}$ & $\{0,5,25t+15,43t+21\}$\\*
$\{0,3t-6,17t+5,36t+14\}$ & $\{0,3t-5,33t+12,50t+20\}$ & $\{0,3t-4,30t+12,43t+17\}$\\
$\{0,3t-2,27t+10,50t+21\}$ & $\{0,3t-1,24t+11,53t+24\}$ & $\{0,3t,30t+15,36t+16\}$\\
$\{0,3t+1,38t+15,52t+23\}$ & $\{0,3t+6,43t+24,52t+24\}$ & $\{0,6t-5,17t+2,39t+14\}$\\
$\{0,6t-4,27t+9,51t+22\}$ & $\{0,6t-3,43t+14,53t+21\}$ & $\{0,6t-2,35t+13,47t+21\}$\\
$\{0,6t-1,29t+11,49t+21\}$ & $\{0,6t,33t+13,45t+19\}$ & $\{0,6t+2,31t+15,49t+20\}$\\
$\{0,6t+3,31t+17,51t+23\}$ & $\{0,6t+4,43t+20,53t+23\}$ & $\{0,9t-4,29t+9,52t+22\}$\\
$\{0,9t-3,27t+8,40t+16\}$ & $\{0,9t-2,45t+17,54t+23\}$ & $\{0,9t-1,40t+17,49t+19\}$\\
$\{0,9t+1,29t+12,54t+24\}$ & $\{0,9t+3,15t+8,50t+23\}$ & $\{0,9t+4,23t+10,47t+20\}$\\
$\{0,9t+5,30t+16,50t+24\}$ & $\{0,10t+4,20t+9,51t+25\}$ & $\{0,10t+6,27t+12,45t+22\}$\\
$\{0,11t+4,33t+15,47t+22\}$ & $\{0,11t+5,23t+9,41t+18\}$ & $\{0,11t+6,36t+17,49t+23\}$\\
$\{0,13t+7,33t+14,53t+26\}$ & $\{0,14t+5,36t+15,53t+22\}$ & $\{0,15t+9,27t+14,54t+25\}$\\*
$\{0,15t+11,18t+8,53t+25\}$ & $\{0,17t+4,31t+14,50t+22\}$ & $\{0,18t+7,30t+14,51t+24\}$\\
\blockcase{$v\equiv 3\pmod{12}$ and $x=4$}
$\{0,3,43t+22,43t+29\}$ & $\{0,4,25t+18,47t+29\}$ & $\{0,5,27t+19,45t+29\}$\\*
$\{0,3t-6,30t+15,43t+20\}$ & $\{0,3t-4,27t+11,50t+26\}$ & $\{0,3t-3,27t+13,50t+25\}$\\
$\{0,3t-2,38t+21,53t+28\}$ & $\{0,3t-1,36t+22,53t+27\}$ & $\{0,3t+6,25t+16,38t+22\}$\\
$\{0,3t+7,43t+31,52t+30\}$ & $\{0,6t-4,29t+12,49t+24\}$ & $\{0,6t-3,33t+15,51t+27\}$\\
$\{0,6t-2,45t+22,51t+30\}$ & $\{0,6t-1,31t+19,49t+26\}$ & $\{0,6t,35t+18,45t+25\}$\\
$\{0,6t+1,33t+16,47t+26\}$ & $\{0,6t+2,29t+16,39t+19\}$ & $\{0,6t+3,12t+8,51t+31\}$\\
$\{0,6t+6,31t+21,49t+27\}$ & $\{0,6t+10,36t+26,53t+33\}$ & $\{0,9t,40t+22,49t+25\}$\\
$\{0,9t+1,15t+10,50t+27\}$ & $\{0,9t+2,20t+9,45t+26\}$ & $\{0,9t+4,36t+21,45t+27\}$\\
$\{0,10t+5,19t+10,43t+23\}$ & $\{0,10t+6,40t+23,51t+29\}$ & $\{0,11t+5,25t+13,52t+29\}$\\
$\{0,11t+8,21t+12,50t+29\}$ & $\{0,12t+6,22t+14,43t+24\}$ & $\{0,13t+7,19t+11,43t+25\}$\\
$\{0,14t+5,29t+14,47t+27\}$ & $\{0,14t+6,35t+19,49t+28\}$ & $\{0,14t+7,33t+19,53t+29\}$\\
$\{0,15t+11,18t+11,54t+31\}$ & $\{0,15t+12,30t+20,53t+31\}$ & $\{0,15t+14,36t+25,53t+34\}$\\
$\{0,17t+8,29t+15,52t+28\}$ & $\{0,18t+8,21t+9,51t+28\}$ & $\{0,18t+9,31t+17,53t+30\}$\\*
$\{0,20t+11,31t+20,53t+32\}$ &  & \\
\blockcase{$v\equiv 3\pmod{12}$ and $x=5$}
$\{0,3,45t+30,45t+35\}$ & $\{0,4,31t+25,45t+33\}$ & $\{0,6,43t+31,49t+36\}$\\*
$\{0,3t-5,30t+18,43t+26\}$ & $\{0,3t-4,27t+14,52t+33\}$ & $\{0,3t-3,24t+13,43t+27\}$\\
$\{0,3t-2,38t+23,53t+36\}$ & $\{0,3t+6,33t+27,50t+36\}$ & $\{0,3t+9,6t+10,41t+31\}$\\
$\{0,6t-4,37t+22,47t+28\}$ & $\{0,6t-2,45t+26,51t+35\}$ & $\{0,6t-1,35t+20,45t+28\}$\\
$\{0,6t+1,47t+31,53t+34\}$ & $\{0,6t+4,35t+23,49t+34\}$ & $\{0,6t+6,18t+14,47t+34\}$\\
$\{0,6t+8,23t+16,47t+37\}$ & $\{0,9t-1,40t+26,49t+28\}$ & $\{0,9t,33t+20,52t+32\}$\\
$\{0,9t+1,39t+23,52t+34\}$ & $\{0,9t+3,40t+27,49t+31\}$ & $\{0,9t+5,27t+17,36t+25\}$\\
$\{0,9t+7,20t+14,47t+32\}$ & $\{0,10t+7,33t+21,45t+31\}$ & $\{0,10t+9,33t+22,53t+38\}$\\
$\{0,11t+6,29t+17,49t+32\}$ & $\{0,11t+8,25t+18,54t+36\}$ & $\{0,11t+9,33t+24,50t+34\}$\\
$\{0,11t+10,33t+26,50t+37\}$ & $\{0,11t+11,31t+22,50t+35\}$ & $\{0,12t+9,29t+16,49t+33\}$\\
$\{0,13t+9,25t+20,52t+35\}$ & $\{0,14t+9,23t+15,38t+24\}$ & $\{0,14t+12,27t+22,47t+35\}$\\
$\{0,15t+10,24t+19,45t+34\}$ & $\{0,15t+11,30t+23,52t+36\}$ & $\{0,15t+14,21t+14,52t+37\}$\\
$\{0,17t+12,35t+22,53t+35\}$ & $\{0,17t+13,20t+12,53t+37\}$ & $\{0,18t+15,24t+17,54t+37\}$\\*
$\{0,22t+14,25t+21,49t+35\}$ & $\{0,24t+16,27t+16,54t+35\}$ & \\
\blockcase{$v\equiv 3\pmod{12}$ and $x=6$}
$\{0,3,40t+34,49t+39\}$ & $\{0,4,12t+13,45t+37\}$ & $\{0,5,33t+31,43t+36\}$\\*
$\{0,6,25t+23,47t+41\}$ & $\{0,8,35t+30,45t+39\}$ & $\{0,3t-3,9t-2,40t+28\}$\\
$\{0,3t-2,25t+19,52t+39\}$ & $\{0,3t-1,36t+28,53t+38\}$ & $\{0,3t+1,30t+26,50t+38\}$\\
$\{0,3t+6,38t+31,41t+38\}$ & $\{0,6t-4,21t+15,51t+37\}$ & $\{0,6t-2,29t+18,51t+38\}$\\
$\{0,6t-1,27t+18,49t+37\}$ & $\{0,6t,27t+21,47t+36\}$ & $\{0,6t+3,30t+21,43t+33\}$\\
$\{0,6t+4,37t+29,51t+42\}$ & $\{0,6t+5,20t+16,29t+24\}$ & $\{0,6t+6,33t+28,47t+38\}$\\
$\{0,6t+8,31t+29,51t+40\}$ & $\{0,6t+9,35t+28,53t+43\}$ & $\{0,6t+11,12t+8,49t+40\}$\\
$\{0,9t,24t+17,49t+35\}$ & $\{0,9t+1,40t+32,49t+34\}$ & $\{0,9t+3,40t+29,52t+40\}$\\
$\{0,9t+4,24t+19,45t+35\}$ & $\{0,9t+6,27t+19,45t+36\}$ & $\{0,9t+7,29t+21,54t+41\}$\\
$\{0,10t+6,41t+34,53t+41\}$ & $\{0,11t+6,41t+33,52t+41\}$ & $\{0,11t+7,35t+27,47t+39\}$\\
$\{0,11t+9,21t+17,50t+40\}$ & $\{0,11t+10,40t+30,54t+42\}$ & $\{0,12t+10,18t+12,43t+34\}$\\
$\{0,12t+14,29t+22,47t+40\}$ & $\{0,13t+11,30t+23,51t+41\}$ & $\{0,14t+9,35t+29,53t+39\}$\\
$\{0,14t+14,31t+27,49t+38\}$ & $\{0,15t+11,33t+27,53t+40\}$ & $\{0,15t+12,30t+25,51t+39\}$\\*
$\{0,15t+14,18t+14,54t+43\}$ & $\{0,20t+17,30t+24,53t+42\}$ & $\{0,27t+16,27t+23,54t+40\}$\\
\blockcase{$v\equiv 3\pmod{12}$ and $x=7$}
$\{0,3,18t+16,45t+42\}$ & $\{0,4,15t+17,36t+34\}$ & $\{0,5,27t+27,47t+44\}$\\*
$\{0,6,33t+34,43t+40\}$ & $\{0,3t-5,9t+7,50t+44\}$ & $\{0,3t-4,30t+26,43t+35\}$\\
$\{0,3t-3,33t+25,36t+32\}$ & $\{0,3t-2,25t+21,50t+43\}$ & $\{0,3t-1,30t+27,43t+37\}$\\
$\{0,3t,14t+11,50t+42\}$ & $\{0,3t+1,24t+21,41t+36\}$ & $\{0,3t+6,15t+16,33t+31\}$\\
$\{0,3t+8,43t+45,52t+46\}$ & $\{0,6t-3,29t+21,49t+40\}$ & $\{0,6t-2,43t+33,49t+42\}$\\
$\{0,6t-1,31t+27,51t+45\}$ & $\{0,6t,29t+23,51t+44\}$ & $\{0,6t+1,35t+29,47t+41\}$\\
$\{0,6t+2,43t+36,53t+49\}$ & $\{0,6t+4,31t+31,49t+43\}$ & $\{0,6t+8,39t+37,51t+46\}$\\
$\{0,6t+10,31t+30,53t+50\}$ & $\{0,6t+11,23t+21,45t+45\}$ & $\{0,9t+2,40t+34,50t+41\}$\\
$\{0,9t+3,33t+26,52t+45\}$ & $\{0,9t+4,45t+41,54t+47\}$ & $\{0,9t+8,40t+36,54t+48\}$\\
$\{0,10t+5,43t+38,53t+46\}$ & $\{0,10t+9,29t+26,39t+36\}$ & $\{0,10t+11,27t+24,39t+35\}$\\
$\{0,10t+12,25t+24,50t+47\}$ & $\{0,11t+10,33t+32,52t+48\}$ & $\{0,12t+8,35t+30,49t+44\}$\\
$\{0,13t+11,38t+36,51t+48\}$ & $\{0,14t+10,20t+16,50t+45\}$ & $\{0,14t+13,35t+32,50t+46\}$\\
$\{0,14t+15,31t+26,52t+49\}$ & $\{0,15t+15,36t+36,53t+48\}$ & $\{0,18t+14,35t+28,53t+47\}$\\
$\{0,18t+17,24t+22,51t+47\}$ & $\{0,18t+18,27t+23,47t+43\}$ & $\{0,19t+18,33t+27,54t+49\}$\\*
$\{0,21t+18,27t+21,52t+47\}$ &  & \\
\blockcase{$v\equiv 3\pmod{12}$ and $x=8$}
$\{0,4,36t+37,45t+48\}$ & $\{0,5,25t+29,45t+47\}$ & $\{0,6,40t+45,43t+45\}$\\*
$\{0,7,31t+38,49t+51\}$ & $\{0,3t-4,30t+28,43t+42\}$ & $\{0,3t-2,33t+32,43t+41\}$\\
$\{0,3t-1,36t+35,50t+49\}$ & $\{0,3t+1,3t+10,52t+51\}$ & $\{0,3t+6,23t+22,50t+52\}$\\
$\{0,3t+7,43t+48,52t+50\}$ & $\{0,3t+8,25t+30,52t+53\}$ & $\{0,3t+9,38t+36,41t+48\}$\\
$\{0,6t-1,45t+39,51t+50\}$ & $\{0,6t+1,37t+36,47t+47\}$ & $\{0,6t+2,45t+43,51t+52\}$\\
$\{0,6t+3,35t+31,47t+48\}$ & $\{0,6t+4,31t+32,49t+48\}$ & $\{0,6t+8,31t+34,51t+49\}$\\
$\{0,6t+10,33t+34,53t+55\}$ & $\{0,6t+12,27t+31,41t+44\}$ & $\{0,6t+13,31t+36,53t+57\}$\\
$\{0,9t+3,40t+40,49t+47\}$ & $\{0,9t+4,38t+33,49t+46\}$ & $\{0,9t+6,29t+25,52t+49\}$\\
$\{0,9t+9,39t+39,54t+54\}$ & $\{0,10t+10,31t+33,53t+56\}$ & $\{0,11t+8,35t+29,50t+50\}$\\
$\{0,11t+9,36t+34,49t+49\}$ & $\{0,11t+10,17t+15,35t+34\}$ & $\{0,12t+10,23t+21,35t+33\}$\\
$\{0,12t+11,18t+17,39t+38\}$ & $\{0,12t+13,12t+16,41t+43\}$ & $\{0,12t+14,27t+26,51t+51\}$\\
$\{0,14t+12,29t+31,50t+51\}$ & $\{0,14t+15,25t+27,52t+52\}$ & $\{0,15t+14,24t+26,53t+52\}$\\
$\{0,15t+16,33t+31,53t+51\}$ & $\{0,15t+17,24t+22,45t+46\}$ & $\{0,15t+18,30t+31,50t+48\}$\\
$\{0,15t+20,36t+38,53t+54\}$ & $\{0,17t+14,35t+36,53t+50\}$ & $\{0,18t+18,30t+33,53t+53\}$\\*
$\{0,18t+20,27t+28,45t+49\}$ & $\{0,21t+22,30t+32,54t+55\}$ & \\
\end{remainingblocks}

\par\medskip
\Needspace{6\baselineskip}
\noindent\textbf{Lemma~\ref{lem:pack10}.}\quad $v=108t+12x+21$, $t\ge 4$, $0\le x\le 8$.
\begin{remainingblocks}
\blockcase{$v\equiv 9\pmod{12}$ and $x=0$}
$\{0,1,24t+9,49t+23\}$ & $\{0,2,30t+16,50t+23\}$ & $\{0,3,9t-4,45t+10\}$\\*
$\{0,5,27t+12,45t+18\}$ & $\{0,6,45t+21,45t+28\}$ & $\{0,8,24t+14,45t+24\}$\\
$\{0,3t-2,18t+2,24t+11\}$ & $\{0,3t,24t+12,33t+15\}$ & $\{0,3t+1,38t+14,50t+24\}$\\
$\{0,3t+4,6t+3,30t+18\}$ & $\{0,6t-9,37t+15,51t+21\}$ & $\{0,6t-7,37t+12,47t+15\}$\\
$\{0,6t-6,36t+15,45t+5\}$ & $\{0,6t-5,37t+13,43t+11\}$ & $\{0,6t-4,24t+4,45t+11\}$\\
$\{0,6t-3,35t+10,47t+21\}$ & $\{0,6t-1,18t+3,45t+19\}$ & $\{0,6t,27t+11,45t+12\}$\\
$\{0,6t+1,27t+10,45t+17\}$ & $\{0,6t+7,35t+12,49t+16\}$ & $\{0,6t+12,30t+19,45t+26\}$\\
$\{0,9t-2,40t+18,49t+17\}$ & $\{0,9t+1,38t+13,49t+18\}$ & $\{0,9t+2,39t+19,50t+22\}$\\
$\{0,9t+4,20t+8,50t+20\}$ & $\{0,9t+5,24t+13,39t+18\}$ & $\{0,10t+4,39t+13,51t+22\}$\\
$\{0,10t+5,30t+11,45t+14\}$ & $\{0,10t+6,33t+13,45t+20\}$ & $\{0,11t+6,35t+16,47t+19\}$\\
$\{0,12t+5,30t+10,49t+19\}$ & $\{0,12t+6,29t+7,47t+17\}$ & $\{0,14t+5,29t+11,49t+20\}$\\*
$\{0,18t-1,24t+5,49t+21\}$ & $\{0,18t,18t+4,45t+9\}$ & $\{0,18t+9,21t+6,39t+17\}$\\
\blockcase{$v\equiv 9\pmod{12}$ and $x=1$}
$\{0,1,24t+13,51t+24\}$ & $\{0,2,40t+18,52t+24\}$ & $\{0,3,45t+20,45t+24\}$\\*
$\{0,5,37t+17,43t+22\}$ & $\{0,6,35t+17,45t+22\}$ & $\{0,7,30t+18,45t+26\}$\\
$\{0,3t-4,18t+2,43t+18\}$ & $\{0,3t-3,23t+8,50t+21\}$ & $\{0,3t-2,24t+10,38t+14\}$\\
$\{0,3t-1,23t+9,50t+24\}$ & $\{0,3t,33t+17,43t+20\}$ & $\{0,3t+1,27t+16,41t+19\}$\\
$\{0,3t+4,18t+9,27t+12\}$ & $\{0,3t+5,30t+12,52t+23\}$ & $\{0,3t+7,41t+24,50t+22\}$\\
$\{0,6t-9,37t+14,51t+21\}$ & $\{0,6t-6,45t+13,51t+22\}$ & $\{0,6t-4,36t+15,45t+11\}$\\
$\{0,6t-3,37t+15,43t+13\}$ & $\{0,6t-1,35t+10,47t+19\}$ & $\{0,6t,24t+11,30t+14\}$\\
$\{0,6t+1,27t+14,47t+23\}$ & $\{0,6t+6,30t+13,39t+18\}$ & $\{0,6t+7,31t+21,49t+22\}$\\
$\{0,9t,40t+17,49t+21\}$ & $\{0,9t+1,18t+3,47t+17\}$ & $\{0,10t+4,30t+16,50t+23\}$\\
$\{0,10t+6,27t+10,45t+18\}$ & $\{0,10t+7,39t+16,49t+24\}$ & $\{0,11t+5,29t+12,49t+20\}$\\
$\{0,11t+6,23t+10,35t+15\}$ & $\{0,12t+3,18t+5,33t+14\}$ & $\{0,12t+7,33t+16,47t+21\}$\\
$\{0,12t+10,31t+19,49t+23\}$ & $\{0,14t+6,29t+13,49t+19\}$ & $\{0,15t+11,30t+15,51t+25\}$\\*
$\{0,18t+6,27t+5,45t+15\}$ &  & \\
\blockcase{$v\equiv 9\pmod{12}$ and $x=2$}
$\{0,3,39t+18,45t+18\}$ & $\{0,5,40t+20,43t+16\}$ & $\{0,7,35t+18,45t+23\}$\\*
$\{0,3t-6,17t+1,50t+19\}$ & $\{0,3t-3,24t+9,38t+12\}$ & $\{0,3t-2,30t+11,53t+20\}$\\
$\{0,3t-1,33t+16,50t+21\}$ & $\{0,3t,21t+9,27t+14\}$ & $\{0,3t+1,24t+12,53t+21\}$\\
$\{0,3t+5,24t+15,41t+18\}$ & $\{0,6t-9,6t-5,51t+22\}$ & $\{0,6t-6,37t+13,47t+16\}$\\
$\{0,6t-4,45t+13,51t+25\}$ & $\{0,6t-3,37t+15,49t+16\}$ & $\{0,6t-2,6t-1,39t+13\}$\\
$\{0,6t+1,43t+15,49t+21\}$ & $\{0,6t+2,31t+17,49t+19\}$ & $\{0,6t+3,30t+16,51t+23\}$\\
$\{0,6t+7,30t+14,45t+19\}$ & $\{0,6t+9,35t+16,49t+22\}$ & $\{0,9t-4,40t+16,54t+21\}$\\
$\{0,9t-2,27t+11,54t+20\}$ & $\{0,9t-1,39t+11,49t+18\}$ & $\{0,9t+1,45t+17,54t+22\}$\\
$\{0,9t+2,30t+10,49t+20\}$ & $\{0,9t+3,21t+13,39t+16\}$ & $\{0,9t+4,23t+8,50t+24\}$\\
$\{0,10t+4,35t+17,53t+22\}$ & $\{0,10t+6,30t+15,50t+23\}$ & $\{0,12t+2,27t+10,39t+14\}$\\
$\{0,12t+6,24t+11,53t+23\}$ & $\{0,12t+7,24t+10,47t+20\}$ & $\{0,12t+9,30t+19,47t+18\}$\\
$\{0,14t+8,35t+14,53t+18\}$ & $\{0,15t+6,30t+18,50t+25\}$ & $\{0,18t+6,18t+8,45t+14\}$\\*
$\{0,18t+7,29t+11,53t+19\}$ & $\{0,18t+11,21t+15,51t+24\}$ & \\
\blockcase{$v\equiv 9\pmod{12}$ and $x=3$}
$\{0,1,37t+20,52t+28\}$ & $\{0,2,35t+18,38t+21\}$ & $\{0,3,18t+11,40t+23\}$\\*
$\{0,4,24t+15,45t+25\}$ & $\{0,5,35t+20,45t+28\}$ & $\{0,3t-6,30t+14,43t+20\}$\\
$\{0,3t-5,33t+16,50t+24\}$ & $\{0,3t-4,17t+6,36t+18\}$ & $\{0,3t-3,33t+15,43t+22\}$\\
$\{0,3t-2,15t+7,50t+26\}$ & $\{0,3t-1,23t+10,50t+25\}$ & $\{0,3t,9t+5,33t+19\}$\\
$\{0,3t+4,21t+13,50t+29\}$ & $\{0,3t+6,41t+26,50t+27\}$ & $\{0,6t-5,27t+10,51t+27\}$\\
$\{0,6t-4,43t+17,53t+26\}$ & $\{0,6t-3,17t+5,39t+18\}$ & $\{0,6t-2,37t+18,49t+23\}$\\
$\{0,6t-1,45t+20,51t+29\}$ & $\{0,6t,20t+9,47t+23\}$ & $\{0,6t+1,31t+18,49t+24\}$\\
$\{0,6t+2,36t+19,49t+26\}$ & $\{0,6t+3,33t+20,47t+27\}$ & $\{0,6t+6,33t+18,51t+28\}$\\
$\{0,6t+7,27t+19,45t+26\}$ & $\{0,6t+8,31t+22,49t+27\}$ & $\{0,9t-2,27t+11,40t+19\}$\\
$\{0,9t-1,45t+19,54t+26\}$ & $\{0,9t,29t+13,52t+26\}$ & $\{0,9t+2,12t+7,29t+14\}$\\
$\{0,9t+3,40t+22,54t+27\}$ & $\{0,9t+4,30t+15,49t+25\}$ & $\{0,10t+6,35t+21,50t+30\}$\\
$\{0,11t+6,23t+12,50t+28\}$ & $\{0,11t+7,35t+17,54t+28\}$ & $\{0,14t+8,24t+13,53t+28\}$\\*
$\{0,15t+11,29t+17,53t+29\}$ & $\{0,15t+12,25t+16,52t+29\}$ & $\{0,20t+10,23t+11,53t+27\}$\\
\blockcase{$v\equiv 9\pmod{12}$ and $x=4$}
$\{0,1,36t+27,45t+31\}$ & $\{0,2,25t+19,45t+29\}$ & $\{0,3,39t+26,53t+35\}$\\*
$\{0,4,23t+17,45t+32\}$ & $\{0,5,29t+20,43t+31\}$ & $\{0,3t-6,33t+18,50t+28\}$\\
$\{0,3t-5,17t+7,36t+20\}$ & $\{0,3t-4,30t+17,43t+25\}$ & $\{0,3t-1,30t+19,50t+31\}$\\
$\{0,3t,17t+8,53t+33\}$ & $\{0,3t+1,36t+22,50t+32\}$ & $\{0,3t+3,18t+15,33t+24\}$\\
$\{0,3t+4,21t+15,38t+24\}$ & $\{0,3t+5,33t+23,53t+34\}$ & $\{0,3t+6,43t+32,52t+33\}$\\
$\{0,6t-4,17t+6,39t+22\}$ & $\{0,6t-3,43t+22,53t+30\}$ & $\{0,6t-2,27t+15,51t+32\}$\\
$\{0,6t-1,31t+21,49t+28\}$ & $\{0,6t,36t+23,47t+28\}$ & $\{0,6t+1,29t+16,53t+31\}$\\
$\{0,6t+2,31t+22,49t+30\}$ & $\{0,6t+3,29t+17,41t+26\}$ & $\{0,6t+5,9t+2,49t+29\}$\\
$\{0,6t+6,39t+25,45t+33\}$ & $\{0,6t+7,20t+14,53t+36\}$ & $\{0,6t+9,31t+24,41t+31\}$\\
$\{0,9t-2,45t+26,54t+33\}$ & $\{0,9t-1,29t+14,52t+32\}$ & $\{0,9t,27t+16,40t+25\}$\\
$\{0,9t+3,38t+22,49t+31\}$ & $\{0,9t+5,20t+13,38t+23\}$ & $\{0,10t+4,41t+27,51t+33\}$\\
$\{0,11t+7,36t+21,54t+34\}$ & $\{0,12t+7,39t+24,51t+35\}$ & $\{0,12t+10,23t+16,50t+35\}$\\
$\{0,14t+6,35t+19,50t+30\}$ & $\{0,15t+13,25t+18,50t+34\}$ & $\{0,18t+9,21t+16,43t+30\}$\\*
$\{0,18t+14,21t+12,51t+34\}$ &  & \\
\blockcase{$v\equiv 9\pmod{12}$ and $x=5$}
$\{0,1,29t+20,53t+38\}$ & $\{0,3,27t+22,45t+33\}$ & $\{0,3t-8,30t+18,43t+26\}$\\*
$\{0,3t-7,33t+20,50t+33\}$ & $\{0,3t-6,17t+7,36t+24\}$ & $\{0,3t-5,30t+19,43t+28\}$\\
$\{0,3t-4,33t+22,50t+34\}$ & $\{0,3t-3,17t+9,36t+25\}$ & $\{0,3t-2,18t+10,43t+30\}$\\
$\{0,3t-1,22t+14,43t+29\}$ & $\{0,3t,33t+24,39t+27\}$ & $\{0,3t+1,27t+20,50t+36\}$\\
$\{0,3t+3,43t+31,54t+40\}$ & $\{0,3t+4,33t+25,53t+39\}$ & $\{0,3t+5,41t+31,52t+38\}$\\
$\{0,3t+6,12t+10,43t+35\}$ & $\{0,6t-5,17t+6,39t+24\}$ & $\{0,6t-4,43t+25,53t+35\}$\\
$\{0,6t-3,27t+14,51t+35\}$ & $\{0,6t-2,17t+8,39t+25\}$ & $\{0,6t-1,43t+27,53t+36\}$\\
$\{0,6t,27t+16,51t+36\}$ & $\{0,6t+1,37t+27,47t+33\}$ & $\{0,6t+2,35t+23,49t+34\}$\\
$\{0,6t+5,6t+7,53t+41\}$ & $\{0,6t+6,36t+28,45t+35\}$ & $\{0,6t+8,30t+25,53t+40\}$\\
$\{0,9t-3,27t+13,40t+26\}$ & $\{0,9t-2,29t+15,52t+34\}$ & $\{0,9t-1,45t+29,54t+38\}$\\
$\{0,9t,27t+15,40t+27\}$ & $\{0,9t+1,29t+17,52t+35\}$ & $\{0,9t+2,45t+31,54t+39\}$\\
$\{0,9t+3,27t+17,52t+36\}$ & $\{0,9t+5,36t+26,49t+36\}$ & $\{0,10t+7,35t+25,49t+35\}$\\
$\{0,10t+8,30t+23,45t+34\}$ & $\{0,12t+9,23t+17,45t+32\}$ & $\{0,12t+11,31t+24,50t+38\}$\\*
$\{0,13t+11,35t+27,52t+37\}$ & $\{0,15t+13,33t+26,50t+37\}$ & \\
\blockcase{$v\equiv 9\pmod{12}$ and $x=6$}
$\{0,2,30t+24,49t+42\}$ & $\{0,4,41t+39,47t+40\}$ & $\{0,5,45t+37,45t+43\}$\\*
$\{0,7,35t+32,47t+45\}$ & $\{0,8,25t+27,45t+42\}$ & $\{0,3t-2,30t+21,36t+30\}$\\
$\{0,3t,21t+15,33t+26\}$ & $\{0,3t+1,25t+22,39t+32\}$ & $\{0,3t+4,17t+13,54t+44\}$\\
$\{0,3t+5,41t+36,52t+44\}$ & $\{0,3t+6,43t+41,52t+42\}$ & $\{0,3t+7,38t+34,52t+45\}$\\
$\{0,6t-2,29t+17,51t+39\}$ & $\{0,6t-1,37t+32,43t+32\}$ & $\{0,6t+2,36t+29,53t+43\}$\\
$\{0,6t+5,24t+21,51t+41\}$ & $\{0,6t+6,33t+27,39t+35\}$ & $\{0,6t+7,35t+28,53t+46\}$\\
$\{0,6t+10,35t+29,47t+43\}$ & $\{0,6t+11,31t+31,49t+44\}$ & $\{0,6t+14,12t+10,51t+44\}$\\
$\{0,9t+3,21t+18,50t+41\}$ & $\{0,9t+4,30t+25,47t+37\}$ & $\{0,9t+5,40t+34,52t+41\}$\\
$\{0,9t+7,12t+16,47t+42\}$ & $\{0,9t+8,36t+32,54t+43\}$ & $\{0,10t+5,29t+22,51t+42\}$\\
$\{0,10t+6,35t+31,50t+42\}$ & $\{0,10t+7,35t+30,49t+43\}$ & $\{0,10t+8,10t+9,43t+39\}$\\
$\{0,10t+10,43t+34,53t+45\}$ & $\{0,11t+9,33t+28,52t+43\}$ & $\{0,12t+9,31t+25,43t+37\}$\\
$\{0,14t+12,17t+11,54t+45\}$ & $\{0,15t+12,36t+34,53t+44\}$ & $\{0,15t+13,30t+28,54t+46\}$\\
$\{0,15t+14,21t+17,36t+33\}$ & $\{0,15t+17,18t+14,45t+40\}$ & $\{0,18t+17,21t+20,45t+39\}$\\*
$\{0,20t+16,31t+26,51t+43\}$ & $\{0,21t+16,27t+28,52t+46\}$ & $\{0,24t+17,24t+20,49t+41\}$\\
\blockcase{$v\equiv 9\pmod{12}$ and $x=7$}
$\{0,1,47t+46,50t+45\}$ & $\{0,2,45t+39,54t+47\}$ & $\{0,3,27t+29,50t+46\}$\\*
$\{0,4,30t+30,47t+42\}$ & $\{0,5,30t+27,45t+43\}$ & $\{0,7,35t+34,45t+41\}$\\
$\{0,3t-4,33t+28,43t+33\}$ & $\{0,3t-3,43t+35,53t+45\}$ & $\{0,3t+1,38t+32,52t+45\}$\\
$\{0,3t+3,24t+19,36t+32\}$ & $\{0,3t+4,40t+36,50t+47\}$ & $\{0,3t+6,41t+37,52t+47\}$\\
$\{0,3t+7,6t+7,27t+25\}$ & $\{0,3t+9,33t+30,52t+48\}$ & $\{0,6t-2,37t+31,43t+32\}$\\
$\{0,6t-1,30t+23,49t+40\}$ & $\{0,6t,45t+30,51t+47\}$ & $\{0,6t+3,24t+21,45t+36\}$\\
$\{0,6t+5,20t+17,47t+40\}$ & $\{0,6t+6,33t+33,45t+42\}$ & $\{0,6t+8,31t+32,49t+42\}$\\
$\{0,6t+10,41t+39,53t+46\}$ & $\{0,6t+12,24t+23,35t+32\}$ & $\{0,6t+14,41t+38,51t+46\}$\\
$\{0,9t+1,40t+35,54t+46\}$ & $\{0,9t+3,40t+34,52t+46\}$ & $\{0,9t+4,15t+15,39t+35\}$\\
$\{0,9t+7,27t+24,45t+40\}$ & $\{0,10t+9,43t+36,53t+48\}$ & $\{0,12t+10,31t+29,49t+43\}$\\
$\{0,12t+11,24t+25,51t+45\}$ & $\{0,12t+15,30t+28,47t+41\}$ & $\{0,13t+12,23t+18,54t+48\}$\\
$\{0,13t+13,35t+33,52t+44\}$ & $\{0,15t+12,29t+22,50t+42\}$ & $\{0,15t+13,30t+24,54t+50\}$\\
$\{0,15t+14,18t+19,53t+47\}$ & $\{0,15t+17,36t+34,54t+49\}$ & $\{0,17t+10,23t+19,50t+41\}$\\
$\{0,18t+20,24t+22,54t+51\}$ & $\{0,19t+20,22t+18,43t+37\}$ & $\{0,22t+17,25t+25,47t+44\}$\\*
$\{0,24t+27,27t+21,54t+52\}$ &  & \\
\blockcase{$v\equiv 9\pmod{12}$ and $x=8$}
$\{0,1,45t+45,54t+55\}$ & $\{0,3,31t+32,52t+49\}$ & $\{0,5,45t+47,54t+58\}$\\*
$\{0,6,45t+38,45t+46\}$ & $\{0,7,27t+30,45t+41\}$ & $\{0,3t-3,33t+27,52t+44\}$\\
$\{0,3t,30t+22,33t+29\}$ & $\{0,3t+1,36t+34,50t+46\}$ & $\{0,3t+5,38t+35,53t+52\}$\\
$\{0,3t+6,6t+10,27t+26\}$ & $\{0,3t+9,38t+36,53t+54\}$ & $\{0,3t+10,33t+31,54t+56\}$\\
$\{0,6t-4,45t+30,51t+44\}$ & $\{0,6t-1,37t+35,43t+35\}$ & $\{0,6t+2,36t+33,47t+42\}$\\
$\{0,6t+3,37t+33,49t+40\}$ & $\{0,6t+5,41t+41,53t+51\}$ & $\{0,6t+6,47t+44,53t+53\}$\\
$\{0,6t+8,30t+27,45t+43\}$ & $\{0,6t+11,35t+28,41t+44\}$ & $\{0,6t+13,35t+32,47t+49\}$\\
$\{0,9t,40t+34,52t+45\}$ & $\{0,9t+3,9t+5,30t+25\}$ & $\{0,9t+7,15t+14,52t+48\}$\\
$\{0,9t+8,31t+31,49t+45\}$ & $\{0,9t+9,19t+18,52t+52\}$ & $\{0,10t+8,25t+23,50t+44\}$\\
$\{0,10t+10,31t+33,49t+46\}$ & $\{0,10t+11,35t+35,53t+50\}$ & $\{0,11t+8,35t+31,52t+43\}$\\
$\{0,11t+10,41t+42,54t+57\}$ & $\{0,12t+9,33t+30,47t+43\}$ & $\{0,12t+12,29t+23,47t+41\}$\\
$\{0,12t+13,27t+24,52t+51\}$ & $\{0,12t+14,33t+32,52t+47\}$ & $\{0,12t+15,37t+37,52t+50\}$\\
$\{0,12t+16,41t+37,53t+55\}$ & $\{0,15t+12,36t+36,53t+49\}$ & $\{0,17t+14,36t+35,54t+52\}$\\
$\{0,18t+16,21t+15,45t+36\}$ & $\{0,19t+16,19t+20,49t+44\}$ & $\{0,19t+19,25t+20,49t+42\}$\\*
$\{0,21t+19,24t+17,51t+45\}$ & $\{0,22t+22,25t+25,49t+43\}$ & \\
\end{remainingblocks}

\Needspace{11\baselineskip}
\section{Small \texorpdfstring{$(v,4,1)$}{(v,4,1)}-PDPs for Lemma~\ref{lem:pack5}}\label{app:pdp5}
With $d=4$, the difference leave is $\{0,\pm4,\pm8,\pm16,\pm20,\pm24\}$.
\begin{smallblocks}
$v=203$ & $\{0,1,46,93\}$, & $\{0,2,35,85\}$, & $\{0,5,37,99\}$, & $\{0,6,73,87\}$, & $\{0,7,68,86\}$,\\*
 & $\{0,9,63,97\}$, & $\{0,11,66,89\}$, & $\{0,12,65,96\}$, & $\{0,13,64,90\}$, & $\{0,15,59,95\}$,\\*
 & $\{0,17,56,75\}$, & $\{0,21,69,91\}$, & $\{0,25,74,101\}$, & $\{0,28,71,100\}$, & $\{0,30,40,82\}$,\\*
 & $\{0,38,41,98\}$. &  &  &  & \\[3pt]
$v=215$ & $\{0,1,38,95\}$, & $\{0,2,46,98\}$, & $\{0,3,70,89\}$, & $\{0,6,65,77\}$, & $\{0,7,63,90\}$,\\*
 & $\{0,9,49,97\}$, & $\{0,10,41,64\}$, & $\{0,11,72,104\}$, & $\{0,13,75,100\}$, & $\{0,14,69,105\}$,\\*
 & $\{0,15,81,99\}$, & $\{0,17,60,102\}$, & $\{0,21,68,103\}$, & $\{0,22,73,101\}$, & $\{0,26,76,106\}$,\\*
 & $\{0,29,74,107\}$, & $\{0,34,39,92\}$. &  &  & \\[3pt]
$v=227$ & $\{0,1,64,103\}$, & $\{0,2,72,97\}$, & $\{0,5,45,104\}$, & $\{0,6,48,100\}$, & $\{0,7,43,53\}$,\\*
 & $\{0,9,71,105\}$, & $\{0,11,78,101\}$, & $\{0,12,80,93\}$, & $\{0,14,69,87\}$, & $\{0,15,89,106\}$,\\*
 & $\{0,19,76,111\}$, & $\{0,21,77,109\}$, & $\{0,22,66,107\}$, & $\{0,26,75,112\}$, & $\{0,28,79,110\}$,\\*
 & $\{0,29,83,113\}$, & $\{0,33,60,98\}$, & $\{0,47,50,108\}$. &  & \\[3pt]
$v=239$ & $\{0,1,38,49\}$, & $\{0,2,43,102\}$, & $\{0,5,65,112\}$, & $\{0,6,77,99\}$, & $\{0,7,79,111\}$,\\*
 & $\{0,9,82,105\}$, & $\{0,10,88,101\}$, & $\{0,12,81,109\}$, & $\{0,14,89,108\}$, & $\{0,15,61,113\}$,\\*
 & $\{0,18,68,103\}$, & $\{0,21,76,116\}$, & $\{0,26,84,118\}$, & $\{0,27,83,114\}$, & $\{0,29,86,119\}$,\\*
 & $\{0,30,74,110\}$, & $\{0,39,64,106\}$, & $\{0,45,62,115\}$, & $\{0,51,54,117\}$. & \\[3pt]
$v=251$ & $\{0,2,55,116\}$, & $\{0,3,72,122\}$, & $\{0,6,68,106\}$, & $\{0,7,86,109\}$, & $\{0,10,83,108\}$,\\*
 & $\{0,11,65,112\}$, & $\{0,12,92,111\}$, & $\{0,13,22,70\}$, & $\{0,14,78,117\}$, & $\{0,15,89,110\}$,\\*
 & $\{0,17,93,121\}$, & $\{0,18,81,123\}$, & $\{0,26,82,113\}$, & $\{0,27,85,118\}$, & $\{0,29,88,125\}$,\\*
 & $\{0,30,90,124\}$, & $\{0,32,67,107\}$, & $\{0,36,77,120\}$, & $\{0,44,49,115\}$, & $\{0,45,46,97\}$.\\[3pt]
$v=263$ & $\{0,1,71,127\}$, & $\{0,2,75,124\}$, & $\{0,3,53,108\}$, & $\{0,6,78,117\}$, & $\{0,7,81,114\}$,\\*
 & $\{0,9,88,118\}$, & $\{0,10,95,113\}$, & $\{0,11,23,59\}$, & $\{0,13,90,115\}$, & $\{0,14,82,120\}$,\\*
 & $\{0,17,97,116\}$, & $\{0,21,83,125\}$, & $\{0,26,91,119\}$, & $\{0,27,87,128\}$, & $\{0,29,86,121\}$,\\*
 & $\{0,31,94,131\}$, & $\{0,32,96,130\}$, & $\{0,40,84,129\}$, & $\{0,43,58,110\}$, & $\{0,46,51,112\}$,\\*
 & $\{0,47,69,123\}$. &  &  &  & \\[3pt]
$v=275$ & $\{0,1,70,115\}$, & $\{0,2,25,105\}$, & $\{0,3,55,130\}$, & $\{0,5,94,121\}$, & $\{0,7,95,117\}$,\\*
 & $\{0,9,90,128\}$, & $\{0,10,56,71\}$, & $\{0,11,87,124\}$, & $\{0,12,91,123\}$, & $\{0,17,85,126\}$,\\*
 & $\{0,18,82,122\}$, & $\{0,19,73,120\}$, & $\{0,21,83,133\}$, & $\{0,26,77,134\}$, & $\{0,28,93,135\}$,\\*
 & $\{0,29,92,125\}$, & $\{0,30,43,129\}$, & $\{0,31,98,137\}$, & $\{0,34,100,136\}$, & $\{0,35,84,132\}$,\\*
 & $\{0,44,58,118\}$, & $\{0,53,59,131\}$. &  &  & \\[3pt]
$v=287$ & $\{0,2,58,122\}$, & $\{0,3,79,114\}$, & $\{0,6,84,121\}$, & $\{0,9,10,62\}$, & $\{0,11,82,139\}$,\\*
 & $\{0,12,55,138\}$, & $\{0,13,60,137\}$, & $\{0,14,109,130\}$, & $\{0,15,101,132\}$, & $\{0,17,91,136\}$,\\*
 & $\{0,18,106,125\}$, & $\{0,22,103,135\}$, & $\{0,23,96,123\}$, & $\{0,25,92,118\}$, & $\{0,28,89,140\}$,\\*
 & $\{0,29,97,127\}$, & $\{0,33,102,143\}$, & $\{0,34,104,142\}$, & $\{0,36,99,141\}$, & $\{0,40,90,134\}$,\\*
 & $\{0,46,85,133\}$, & $\{0,49,54,129\}$, & $\{0,59,66,131\}$. &  & \\[3pt]
$v=299$ & $\{0,1,18,81\}$, & $\{0,2,79,129\}$, & $\{0,6,68,134\}$, & $\{0,7,99,125\}$, & $\{0,9,103,132\}$,\\*
 & $\{0,10,55,67\}$, & $\{0,11,104,135\}$, & $\{0,13,88,139\}$, & $\{0,14,70,130\}$, & $\{0,15,102,137\}$,\\*
 & $\{0,19,84,133\}$, & $\{0,21,117,140\}$, & $\{0,22,113,143\}$, & $\{0,25,101,145\}$, & $\{0,27,98,138\}$,\\*
 & $\{0,28,97,136\}$, & $\{0,33,105,142\}$, & $\{0,34,107,149\}$, & $\{0,36,110,148\}$, & $\{0,41,100,147\}$,\\*
 & $\{0,46,89,141\}$, & $\{0,48,53,131\}$, & $\{0,54,86,144\}$, & $\{0,61,64,146\}$. & \\[3pt]
$v=311$ & $\{0,1,60,81\}$, & $\{0,2,90,142\}$, & $\{0,3,99,127\}$, & $\{0,5,67,151\}$, & $\{0,6,92,136\}$,\\*
 & $\{0,9,94,134\}$, & $\{0,10,56,79\}$, & $\{0,11,58,149\}$, & $\{0,12,63,131\}$, & $\{0,14,115,137\}$,\\*
 & $\{0,15,108,135\}$, & $\{0,17,126,145\}$, & $\{0,18,122,147\}$, & $\{0,26,103,133\}$, & $\{0,29,100,143\}$,\\*
 & $\{0,31,95,144\}$, & $\{0,32,98,153\}$, & $\{0,33,105,139\}$, & $\{0,35,111,152\}$, & $\{0,37,110,155\}$,\\*
 & $\{0,38,112,154\}$, & $\{0,39,87,141\}$, & $\{0,50,57,132\}$, & $\{0,53,89,150\}$, & $\{0,65,78,148\}$.\\[3pt]
$v=323$ & $\{0,1,91,138\}$, & $\{0,5,7,133\}$, & $\{0,6,67,153\}$, & $\{0,9,112,141\}$, & $\{0,11,21,73\}$,\\*
 & $\{0,12,114,142\}$, & $\{0,13,109,152\}$, & $\{0,14,119,134\}$, & $\{0,17,117,144\}$, & $\{0,18,88,154\}$,\\*
 & $\{0,19,95,159\}$, & $\{0,23,83,148\}$, & $\{0,25,81,156\}$, & $\{0,26,108,149\}$, & $\{0,30,98,129\}$,\\*
 & $\{0,32,110,143\}$, & $\{0,35,104,150\}$, & $\{0,36,113,157\}$, & $\{0,37,116,161\}$, & $\{0,38,118,160\}$,\\*
 & $\{0,39,94,145\}$, & $\{0,48,101,155\}$, & $\{0,49,89,146\}$, & $\{0,50,72,135\}$, & $\{0,58,92,151\}$,\\*
 & $\{0,71,74,158\}$. &  &  &  & \\
\end{smallblocks}

\Needspace{11\baselineskip}

\section{Small \texorpdfstring{$(v,4,1)$}{(v,4,1)}-PDPs for Lemma~\ref{lem:pack7}}\label{app:pdp7}

With $d=4$, the difference leave is $\{0,\pm1,\pm2,\pm4,\pm5,\pm6,\pm7,\pm11\}$.

\begin{smallblocks}
	
	$v=207$ & $\{0,3,82,90\}$, & $\{0,9,56,94\}$, & $\{0,10,59,91\}$, & $\{0,12,64,98\}$, & $\{0,13,67,96\}$,\\*
	
	& $\{0,14,58,89\}$, & $\{0,15,63,99\}$, & $\{0,16,66,93\}$, & $\{0,17,60,88\}$, & $\{0,18,69,92\}$,\\*
	
	& $\{0,19,72,97\}$, & $\{0,21,62,101\}$, & $\{0,22,55,95\}$, & $\{0,24,70,100\}$, & $\{0,35,61,103\}$,\\*
	
	& $\{0,37,57,102\}$. &  &  &  & \\[3pt]
	
	$v=219$ & $\{0,3,64,93\}$, & $\{0,8,63,94\}$, & $\{0,9,54,98\}$, & $\{0,10,59,102\}$, & $\{0,12,69,103\}$,\\*
	
	& $\{0,13,75,96\}$, & $\{0,15,73,97\}$, & $\{0,16,68,100\}$, & $\{0,17,65,105\}$, & $\{0,18,60,95\}$,\\*
	
	& $\{0,19,66,104\}$, & $\{0,20,71,107\}$, & $\{0,22,78,101\}$, & $\{0,25,53,99\}$, & $\{0,26,76,106\}$,\\*
	
	& $\{0,27,41,108\}$, & $\{0,37,70,109\}$. &  &  & \\[3pt]
	
	$v=231$ & $\{0,3,61,99\}$, & $\{0,8,64,98\}$, & $\{0,9,52,100\}$, & $\{0,10,76,107\}$, & $\{0,12,71,106\}$,\\*
	
	& $\{0,13,88,102\}$, & $\{0,15,85,101\}$, & $\{0,17,82,110\}$, & $\{0,20,60,115\}$, & $\{0,21,68,105\}$,\\*
	
	& $\{0,22,72,114\}$, & $\{0,23,74,103\}$, & $\{0,24,57,111\}$, & $\{0,25,78,104\}$, & $\{0,27,46,108\}$,\\*
	
	& $\{0,30,69,113\}$, & $\{0,32,73,109\}$, & $\{0,45,63,112\}$. &  & \\[3pt]
	
	$v=243$ & $\{0,3,88,105\}$, & $\{0,8,76,104\}$, & $\{0,10,70,103\}$, & $\{0,12,63,107\}$, & $\{0,14,67,114\}$,\\*
	
	& $\{0,15,94,116\}$, & $\{0,16,80,115\}$, & $\{0,18,72,110\}$, & $\{0,19,97,117\}$, & $\{0,23,81,112\}$,\\*
	
	& $\{0,24,83,108\}$, & $\{0,27,66,109\}$, & $\{0,29,71,119\}$, & $\{0,30,87,121\}$, & $\{0,32,77,118\}$,\\*
	
	& $\{0,36,62,111\}$, & $\{0,37,50,106\}$, & $\{0,40,61,113\}$, & $\{0,46,55,120\}$. & \\[3pt]
	
	$v=255$ & $\{0,9,41,114\}$, & $\{0,10,94,113\}$, & $\{0,12,74,111\}$, & $\{0,13,89,119\}$, & $\{0,14,83,121\}$,\\*
	
	& $\{0,16,80,109\}$, & $\{0,17,78,117\}$, & $\{0,18,85,116\}$, & $\{0,20,101,124\}$, & $\{0,21,75,118\}$,\\*
	
	& $\{0,22,82,110\}$, & $\{0,24,87,120\}$, & $\{0,25,91,127\}$, & $\{0,26,72,112\}$, & $\{0,27,71,122\}$,\\*
	
	& $\{0,34,79,126\}$, & $\{0,35,77,125\}$, & $\{0,49,52,108\}$, & $\{0,50,58,115\}$, & $\{0,53,68,123\}$.\\[3pt]
	
	$v=267$ & $\{0,3,78,114\}$, & $\{0,8,69,113\}$, & $\{0,10,70,120\}$, & $\{0,12,94,121\}$, & $\{0,13,103,117\}$,\\*
	
	& $\{0,15,92,116\}$, & $\{0,16,67,123\}$, & $\{0,17,42,115\}$, & $\{0,19,91,131\}$, & $\{0,20,96,126\}$,\\*
	
	& $\{0,21,87,118\}$, & $\{0,22,68,130\}$, & $\{0,23,86,125\}$, & $\{0,26,64,119\}$, & $\{0,29,88,129\}$,\\*
	
	& $\{0,32,84,127\}$, & $\{0,34,79,133\}$, & $\{0,35,53,124\}$, & $\{0,37,65,122\}$, & $\{0,47,80,128\}$,\\*
	
	& $\{0,49,58,132\}$. &  &  &  & \\[3pt]
	
	$v=279$ & $\{0,8,65,118\}$, & $\{0,9,116,126\}$, & $\{0,12,97,124\}$, & $\{0,13,79,122\}$, & $\{0,14,78,127\}$,\\*
	
	& $\{0,16,114,131\}$, & $\{0,18,88,120\}$, & $\{0,19,86,125\}$, & $\{0,20,89,123\}$, & $\{0,21,80,121\}$,\\*
	
	& $\{0,22,25,130\}$, & $\{0,24,72,135\}$, & $\{0,28,101,132\}$, & $\{0,29,84,119\}$, & $\{0,30,92,129\}$,\\*
	
	& $\{0,33,77,128\}$, & $\{0,38,74,134\}$, & $\{0,42,82,136\}$, & $\{0,45,91,138\}$, & $\{0,50,76,137\}$,\\*
	
	& $\{0,52,75,133\}$, & $\{0,56,71,139\}$. &  &  & \\[3pt]
	
	$v=291$ & $\{0,3,85,124\}$, & $\{0,10,101,127\}$, & $\{0,12,104,123\}$, & $\{0,13,115,131\}$, & $\{0,14,80,128\}$,\\*
	
	& $\{0,15,120,137\}$, & $\{0,20,76,136\}$, & $\{0,21,73,134\}$, & $\{0,22,100,141\}$, & $\{0,23,90,133\}$,\\*
	
	& $\{0,27,35,130\}$, & $\{0,28,96,125\}$, & $\{0,31,89,129\}$, & $\{0,32,79,144\}$, & $\{0,34,93,142\}$,\\*
	
	& $\{0,36,107,145\}$, & $\{0,37,99,143\}$, & $\{0,42,75,126\}$, & $\{0,45,70,139\}$, & $\{0,46,55,132\}$,\\*
	
	& $\{0,50,74,138\}$, & $\{0,53,83,140\}$, & $\{0,54,72,135\}$. &  & \\[3pt]
	
	$v=303$ & $\{0,8,117,134\}$, & $\{0,9,67,136\}$, & $\{0,12,108,130\}$, & $\{0,13,86,129\}$, & $\{0,14,93,128\}$,\\*
	
	& $\{0,15,89,138\}$, & $\{0,18,102,133\}$, & $\{0,19,64,140\}$, & $\{0,20,97,139\}$, & $\{0,21,112,141\}$,\\*
	
	& $\{0,23,57,147\}$, & $\{0,25,81,132\}$, & $\{0,26,111,151\}$, & $\{0,27,30,131\}$, & $\{0,28,103,150\}$,\\*
	
	& $\{0,32,100,137\}$, & $\{0,33,71,143\}$, & $\{0,36,88,149\}$, & $\{0,39,99,145\}$, & $\{0,44,92,142\}$,\\*
	
	& $\{0,53,94,148\}$, & $\{0,55,65,135\}$, & $\{0,59,83,146\}$, & $\{0,62,78,144\}$. & \\[3pt]
	
	$v=315$ & $\{0,8,119,139\}$, & $\{0,9,75,134\}$, & $\{0,12,104,138\}$, & $\{0,13,83,133\}$, & $\{0,14,105,144\}$,\\*
	
	& $\{0,15,113,136\}$, & $\{0,16,84,145\}$, & $\{0,17,102,140\}$, & $\{0,18,28,150\}$, & $\{0,19,86,143\}$,\\*
	
	& $\{0,21,110,137\}$, & $\{0,24,106,142\}$, & $\{0,26,107,154\}$, & $\{0,30,78,157\}$, & $\{0,31,76,148\}$,\\*
	
	& $\{0,33,77,141\}$, & $\{0,35,93,149\}$, & $\{0,37,99,152\}$, & $\{0,40,94,135\}$, & $\{0,42,71,151\}$,\\*
	
	& $\{0,43,103,155\}$, & $\{0,46,49,146\}$, & $\{0,51,73,147\}$, & $\{0,55,87,156\}$, & $\{0,63,88,153\}$.\\[3pt]
	
	$v=327$ & $\{0,8,76,138\}$, & $\{0,9,120,144\}$, & $\{0,10,73,139\}$, & $\{0,12,110,146\}$, & $\{0,14,103,147\}$,\\*
	
	& $\{0,15,92,140\}$, & $\{0,16,118,143\}$, & $\{0,18,113,150\}$, & $\{0,20,136,157\}$, & $\{0,23,61,151\}$,\\*
	
	& $\{0,27,107,142\}$, & $\{0,28,85,159\}$, & $\{0,29,99,153\}$, & $\{0,30,97,152\}$, & $\{0,31,87,145\}$,\\*
	
	& $\{0,32,49,155\}$, & $\{0,33,108,154\}$, & $\{0,34,117,160\}$, & $\{0,39,52,148\}$, & $\{0,41,88,141\}$,\\*
	
	& $\{0,42,101,161\}$, & $\{0,45,71,149\}$, & $\{0,50,69,162\}$, & $\{0,51,91,156\}$, & $\{0,64,86,158\}$,\\*
	
	& $\{0,79,82,163\}$. &  &  &  & \\[3pt]
	
	$v=339$ & $\{0,9,129,148\}$, & $\{0,10,123,151\}$, & $\{0,13,104,147\}$, & $\{0,14,94,149\}$, & $\{0,16,100,146\}$,\\*
	
	& $\{0,17,102,144\}$, & $\{0,18,30,158\}$, & $\{0,20,35,145\}$, & $\{0,21,107,157\}$, & $\{0,22,78,160\}$,\\*
	
	& $\{0,23,96,154\}$, & $\{0,24,112,161\}$, & $\{0,25,95,167\}$, & $\{0,26,109,143\}$, & $\{0,27,92,159\}$,\\*
	
	& $\{0,31,93,153\}$, & $\{0,32,111,165\}$, & $\{0,33,108,152\}$, & $\{0,36,99,150\}$, & $\{0,37,106,163\}$,\\*
	
	& $\{0,38,41,156\}$, & $\{0,40,87,164\}$, & $\{0,48,101,169\}$, & $\{0,52,97,168\}$, & $\{0,59,98,162\}$,\\*
	
	& $\{0,61,90,166\}$, & $\{0,66,74,155\}$. &  &  & \\[3pt]
	
	$v=351$ & $\{0,9,140,153\}$, & $\{0,12,95,157\}$, & $\{0,14,101,156\}$, & $\{0,15,75,148\}$, & $\{0,17,136,164\}$,\\*
	
	& $\{0,18,47,161\}$, & $\{0,19,110,160\}$, & $\{0,20,109,154\}$, & $\{0,21,102,159\}$, & $\{0,22,99,152\}$,\\*
	
	& $\{0,23,26,149\}$, & $\{0,24,137,170\}$, & $\{0,30,104,165\}$, & $\{0,31,116,155\}$, & $\{0,32,129,171\}$,\\*
	
	& $\{0,34,100,151\}$, & $\{0,36,115,163\}$, & $\{0,37,93,162\}$, & $\{0,38,96,150\}$, & $\{0,40,65,168\}$,\\*
	
	& $\{0,41,121,173\}$, & $\{0,44,120,166\}$, & $\{0,49,59,167\}$, & $\{0,63,98,169\}$, & $\{0,64,107,175\}$,\\*
	
	& $\{0,67,94,172\}$, & $\{0,70,86,158\}$, & $\{0,82,90,174\}$. &  & \\[3pt]
	
	$v=363$ & $\{0,3,90,155\}$, & $\{0,9,81,156\}$, & $\{0,10,64,158\}$, & $\{0,13,137,162\}$, & $\{0,14,134,165\}$,\\*
	
	& $\{0,15,123,153\}$, & $\{0,16,71,159\}$, & $\{0,18,77,163\}$, & $\{0,19,133,161\}$, & $\{0,20,146,170\}$,\\*
	
	& $\{0,21,122,160\}$, & $\{0,23,125,167\}$, & $\{0,27,35,154\}$, & $\{0,34,117,164\}$, & $\{0,36,121,171\}$,\\*
	
	& $\{0,37,98,177\}$, & $\{0,39,128,180\}$, & $\{0,40,131,172\}$, & $\{0,43,76,179\}$, & $\{0,45,67,174\}$,\\*
	
	& $\{0,48,97,166\}$, & $\{0,51,95,157\}$, & $\{0,53,110,168\}$, & $\{0,56,73,169\}$, & $\{0,60,92,176\}$,\\*
	
	& $\{0,63,109,175\}$, & $\{0,68,80,173\}$, & $\{0,70,99,181\}$, & $\{0,74,100,178\}$. & \\[3pt]
	
	$v=375$ & $\{0,8,147,161\}$, & $\{0,10,154,167\}$, & $\{0,12,15,158\}$, & $\{0,16,140,166\}$, & $\{0,17,155,173\}$,\\*
	
	& $\{0,20,29,171\}$, & $\{0,21,136,169\}$, & $\{0,22,108,174\}$, & $\{0,27,90,168\}$, & $\{0,28,145,177\}$,\\*
	
	& $\{0,30,113,160\}$, & $\{0,31,120,159\}$, & $\{0,34,125,165\}$, & $\{0,35,109,162\}$, & $\{0,38,111,175\}$,\\*
	
	& $\{0,41,122,170\}$, & $\{0,44,99,176\}$, & $\{0,45,96,180\}$, & $\{0,49,121,183\}$, & $\{0,52,98,178\}$,\\*
	
	& $\{0,54,119,187\}$, & $\{0,56,106,163\}$, & $\{0,58,101,172\}$, & $\{0,59,95,182\}$, & $\{0,60,97,164\}$,\\*
	
	& $\{0,61,103,179\}$, & $\{0,69,88,181\}$, & $\{0,70,94,186\}$, & $\{0,75,100,185\}$, & $\{0,79,102,184\}$.\\[3pt]
	
	$v=387$ & $\{0,3,22,165\}$, & $\{0,10,149,166\}$, & $\{0,12,158,172\}$, & $\{0,13,141,168\}$, & $\{0,16,134,163\}$,\\*
	
	& $\{0,18,104,169\}$, & $\{0,20,123,181\}$, & $\{0,21,36,178\}$, & $\{0,23,140,177\}$, & $\{0,26,119,174\}$,\\*
	
	& $\{0,28,102,180\}$, & $\{0,30,136,189\}$, & $\{0,31,122,164\}$, & $\{0,32,127,170\}$, & $\{0,35,96,185\}$,\\*
	
	& $\{0,38,113,167\}$, & $\{0,39,48,192\}$, & $\{0,40,112,175\}$, & $\{0,41,101,171\}$, & $\{0,45,107,190\}$,\\*
	
	& $\{0,47,124,173\}$, & $\{0,51,108,188\}$, & $\{0,52,116,183\}$, & $\{0,56,100,176\}$, & $\{0,59,109,191\}$,\\*
	
	& $\{0,66,99,187\}$, & $\{0,68,114,193\}$, & $\{0,69,94,179\}$, & $\{0,71,105,186\}$, & $\{0,73,97,184\}$,\\*
	
	& $\{0,84,92,182\}$. &  &  &  & \\[3pt]
	
	$v=399$ & $\{0,8,152,172\}$, & $\{0,9,156,170\}$, & $\{0,10,13,176\}$, & $\{0,18,101,171\}$, & $\{0,19,34,168\}$,\\*
	
	& $\{0,22,119,177\}$, & $\{0,23,110,174\}$, & $\{0,24,122,178\}$, & $\{0,25,165,192\}$, & $\{0,26,159,188\}$,\\*
	
	& $\{0,28,132,169\}$, & $\{0,30,42,187\}$, & $\{0,31,126,179\}$, & $\{0,32,125,190\}$, & $\{0,33,118,193\}$,\\*
	
	& $\{0,35,129,173\}$, & $\{0,40,111,183\}$, & $\{0,41,131,180\}$, & $\{0,43,127,189\}$, & $\{0,45,102,181\}$,\\*
	
	& $\{0,47,108,184\}$, & $\{0,48,107,198\}$, & $\{0,50,96,185\}$, & $\{0,51,120,175\}$, & $\{0,52,106,194\}$,\\*
	
	& $\{0,63,123,191\}$, & $\{0,66,82,196\}$, & $\{0,67,105,182\}$, & $\{0,73,112,186\}$, & $\{0,78,99,199\}$,\\*
	
	& $\{0,80,116,197\}$, & $\{0,86,103,195\}$. &  &  & \\[3pt]
	
	$v=411$ & $\{0,8,171,180\}$, & $\{0,13,156,175\}$, & $\{0,15,18,179\}$, & $\{0,16,166,183\}$, & $\{0,20,109,173\}$,\\*
	
	& $\{0,21,168,191\}$, & $\{0,22,140,182\}$, & $\{0,25,37,194\}$, & $\{0,28,123,186\}$, & $\{0,29,114,188\}$,\\*
	
	& $\{0,30,130,184\}$, & $\{0,31,129,176\}$, & $\{0,32,134,187\}$, & $\{0,33,101,185\}$, & $\{0,35,49,200\}$,\\*
	
	& $\{0,36,111,178\}$, & $\{0,38,135,174\}$, & $\{0,41,107,190\}$, & $\{0,43,137,181\}$, & $\{0,46,133,192\}$,\\*
	
	& $\{0,48,108,196\}$, & $\{0,50,132,189\}$, & $\{0,58,110,202\}$, & $\{0,61,112,177\}$, & $\{0,62,117,203\}$,\\*
	
	& $\{0,69,103,193\}$, & $\{0,70,80,195\}$, & $\{0,71,127,199\}$, & $\{0,73,113,204\}$, & $\{0,76,121,198\}$,\\*
	
	& $\{0,78,104,197\}$, & $\{0,79,106,205\}$, & $\{0,81,105,201\}$. &  & \\[3pt]
	
	$v=423$ & $\{0,3,168,178\}$, & $\{0,8,167,184\}$, & $\{0,9,163,182\}$, & $\{0,14,112,191\}$, & $\{0,16,162,187\}$,\\*
	
	& $\{0,18,169,192\}$, & $\{0,27,160,197\}$, & $\{0,29,149,181\}$, & $\{0,30,58,188\}$, & $\{0,34,166,206\}$,\\*
	
	& $\{0,35,126,190\}$, & $\{0,38,114,199\}$, & $\{0,39,117,180\}$, & $\{0,41,147,198\}$, & $\{0,43,150,207\}$,\\*
	
	& $\{0,44,136,186\}$, & $\{0,46,93,183\}$, & $\{0,48,70,179\}$, & $\{0,53,140,196\}$, & $\{0,54,66,210\}$,\\*
	
	& $\{0,55,81,208\}$, & $\{0,59,139,204\}$, & $\{0,60,105,189\}$, & $\{0,61,94,209\}$, & $\{0,62,111,200\}$,\\*
	
	& $\{0,67,82,201\}$, & $\{0,68,99,203\}$, & $\{0,69,121,194\}$, & $\{0,71,95,195\}$, & $\{0,72,108,185\}$,\\*
	
	& $\{0,74,116,202\}$, & $\{0,75,96,193\}$, & $\{0,83,103,205\}$, & $\{0,88,101,211\}$. & \\[3pt]
	
	$v=435$ & $\{0,9,164,185\}$, & $\{0,10,27,190\}$, & $\{0,12,141,193\}$, & $\{0,13,175,195\}$, & $\{0,14,97,183\}$,\\*
	
	& $\{0,15,161,192\}$, & $\{0,18,119,191\}$, & $\{0,22,160,194\}$, & $\{0,23,131,189\}$, & $\{0,24,32,202\}$,\\*
	
	& $\{0,25,174,204\}$, & $\{0,28,118,186\}$, & $\{0,29,122,197\}$, & $\{0,33,136,184\}$, & $\{0,35,104,200\}$,\\*
	
	& $\{0,39,76,210\}$, & $\{0,40,145,199\}$, & $\{0,41,88,208\}$, & $\{0,42,45,198\}$, & $\{0,43,130,187\}$,\\*
	
	& $\{0,44,150,196\}$, & $\{0,49,126,188\}$, & $\{0,51,114,205\}$, & $\{0,60,110,217\}$, & $\{0,61,127,209\}$,\\*
	
	& $\{0,64,123,207\}$, & $\{0,65,132,212\}$, & $\{0,70,125,203\}$, & $\{0,71,124,213\}$, & $\{0,73,109,201\}$,\\*
	
	& $\{0,74,112,214\}$, & $\{0,79,135,216\}$, & $\{0,85,111,206\}$, & $\{0,94,113,211\}$, & $\{0,99,115,215\}$.\\
	
\end{smallblocks}

\Needspace{11\baselineskip}
\section{Small \texorpdfstring{$(v,4,1)$}{(v,4,1)}-PDPs for Lemma~\ref{lem:pack10}}\label{app:pdp10}
With $d=4$, the difference leave is $\{0,\pm4,\pm8,\pm12,\pm16,\pm20,\pm24,\pm28,\pm32,\pm36,\pm40\}$.
\begin{smallblocks}
$v=213$ & $\{0,3,45,94\}$, & $\{0,5,67,88\}$, & $\{0,6,53,101\}$, & $\{0,7,59,97\}$, & $\{0,9,74,93\}$,\\*
 & $\{0,10,70,92\}$, & $\{0,11,75,89\}$, & $\{0,13,68,99\}$, & $\{0,15,73,96\}$, & $\{0,17,71,104\}$,\\*
 & $\{0,18,69,103\}$, & $\{0,25,66,105\}$, & $\{0,26,72,102\}$, & $\{0,27,77,106\}$, & $\{0,35,37,98\}$,\\*
 & $\{0,43,44,100\}$. &  &  &  & \\[3pt]
$v=225$ & $\{0,1,64,107\}$, & $\{0,3,59,93\}$, & $\{0,5,76,102\}$, & $\{0,6,66,104\}$, & $\{0,7,77,95\}$,\\*
 & $\{0,9,54,100\}$, & $\{0,10,51,99\}$, & $\{0,11,68,105\}$, & $\{0,14,75,92\}$, & $\{0,15,73,96\}$,\\*
 & $\{0,19,72,103\}$, & $\{0,21,86,108\}$, & $\{0,25,80,110\}$, & $\{0,27,74,109\}$, & $\{0,29,79,112\}$,\\*
 & $\{0,39,52,101\}$, & $\{0,42,44,111\}$. &  &  & \\[3pt]
$v=237$ & $\{0,1,68,95\}$, & $\{0,2,60,105\}$, & $\{0,5,79,92\}$, & $\{0,7,57,106\}$, & $\{0,9,46,110\}$,\\*
 & $\{0,10,73,108\}$, & $\{0,11,70,113\}$, & $\{0,14,85,107\}$, & $\{0,15,81,112\}$, & $\{0,17,82,100\}$,\\*
 & $\{0,19,80,109\}$, & $\{0,21,76,117\}$, & $\{0,23,75,114\}$, & $\{0,25,78,111\}$, & $\{0,26,77,115\}$,\\*
 & $\{0,30,84,118\}$, & $\{0,42,48,104\}$, & $\{0,44,47,116\}$. &  & \\[3pt]
$v=249$ & $\{0,1,62,104\}$, & $\{0,2,65,116\}$, & $\{0,3,49,120\}$, & $\{0,5,79,106\}$, & $\{0,6,72,113\}$,\\*
 & $\{0,7,64,75\}$, & $\{0,9,86,105\}$, & $\{0,10,90,108\}$, & $\{0,13,82,112\}$, & $\{0,14,58,111\}$,\\*
 & $\{0,15,70,109\}$, & $\{0,17,76,119\}$, & $\{0,21,73,121\}$, & $\{0,22,89,115\}$, & $\{0,23,83,118\}$,\\*
 & $\{0,25,81,110\}$, & $\{0,31,78,123\}$, & $\{0,33,87,124\}$, & $\{0,34,84,122\}$. & \\[3pt]
$v=261$ & $\{0,1,74,116\}$, & $\{0,3,81,107\}$, & $\{0,5,51,122\}$, & $\{0,6,70,114\}$, & $\{0,7,72,127\}$,\\*
 & $\{0,9,85,112\}$, & $\{0,11,95,110\}$, & $\{0,13,90,119\}$, & $\{0,14,94,111\}$, & $\{0,18,75,123\}$,\\*
 & $\{0,21,88,121\}$, & $\{0,22,101,124\}$, & $\{0,25,87,118\}$, & $\{0,30,83,128\}$, & $\{0,34,92,130\}$,\\*
 & $\{0,35,89,126\}$, & $\{0,41,60,109\}$, & $\{0,43,82,129\}$, & $\{0,50,52,113\}$, & $\{0,56,66,125\}$.\\[3pt]
$v=273$ & $\{0,1,75,123\}$, & $\{0,2,83,129\}$, & $\{0,3,69,119\}$, & $\{0,5,91,105\}$, & $\{0,6,84,110\}$,\\*
 & $\{0,7,60,121\}$, & $\{0,9,85,112\}$, & $\{0,10,72,128\}$, & $\{0,11,98,117\}$, & $\{0,15,59,130\}$,\\*
 & $\{0,17,94,124\}$, & $\{0,21,89,132\}$, & $\{0,22,101,135\}$, & $\{0,23,90,125\}$, & $\{0,25,88,133\}$,\\*
 & $\{0,29,93,126\}$, & $\{0,37,95,136\}$, & $\{0,38,92,134\}$, & $\{0,39,52,109\}$, & $\{0,47,65,120\}$,\\*
 & $\{0,49,80,131\}$. &  &  &  & \\[3pt]
$v=285$ & $\{0,1,78,137\}$, & $\{0,2,50,122\}$, & $\{0,5,85,138\}$, & $\{0,6,90,119\}$, & $\{0,7,81,125\}$,\\*
 & $\{0,9,91,117\}$, & $\{0,10,96,121\}$, & $\{0,13,92,123\}$, & $\{0,14,89,128\}$, & $\{0,15,69,139\}$,\\*
 & $\{0,17,105,126\}$, & $\{0,19,112,135\}$, & $\{0,22,83,129\}$, & $\{0,27,95,130\}$, & $\{0,30,87,132\}$,\\*
 & $\{0,33,97,134\}$, & $\{0,34,99,140\}$, & $\{0,38,100,142\}$, & $\{0,43,94,141\}$, & $\{0,49,52,115\}$,\\*
 & $\{0,55,73,131\}$, & $\{0,56,67,127\}$. &  &  & \\[3pt]
$v=297$ & $\{0,1,49,136\}$, & $\{0,2,75,121\}$, & $\{0,6,59,131\}$, & $\{0,7,91,122\}$, & $\{0,9,89,132\}$,\\*
 & $\{0,10,62,144\}$, & $\{0,11,101,128\}$, & $\{0,13,92,126\}$, & $\{0,14,109,130\}$, & $\{0,15,111,129\}$,\\*
 & $\{0,17,94,127\}$, & $\{0,19,70,139\}$, & $\{0,22,76,140\}$, & $\{0,23,97,147\}$, & $\{0,26,93,138\}$,\\*
 & $\{0,29,100,137\}$, & $\{0,30,98,133\}$, & $\{0,38,104,143\}$, & $\{0,41,106,148\}$, & $\{0,44,99,146\}$,\\*
 & $\{0,56,81,142\}$, & $\{0,57,60,145\}$, & $\{0,58,63,141\}$. &  & \\[3pt]
$v=309$ & $\{0,1,57,131\}$, & $\{0,2,95,120\}$, & $\{0,3,86,149\}$, & $\{0,5,99,129\}$, & $\{0,6,68,147\}$,\\*
 & $\{0,7,58,140\}$, & $\{0,9,96,125\}$, & $\{0,11,101,132\}$, & $\{0,14,91,151\}$, & $\{0,15,103,138\}$,\\*
 & $\{0,17,115,136\}$, & $\{0,18,102,135\}$, & $\{0,19,69,145\}$, & $\{0,22,92,144\}$, & $\{0,23,78,150\}$,\\*
 & $\{0,26,107,134\}$, & $\{0,34,100,143\}$, & $\{0,37,110,148\}$, & $\{0,39,104,153\}$, & $\{0,41,112,154\}$,\\*
 & $\{0,45,89,142\}$, & $\{0,46,105,152\}$, & $\{0,48,61,128\}$, & $\{0,54,64,139\}$. & \\[3pt]
$v=321$ & $\{0,1,88,132\}$, & $\{0,2,52,151\}$, & $\{0,3,86,92\}$, & $\{0,5,73,148\}$, & $\{0,7,60,142\}$,\\*
 & $\{0,9,90,153\}$, & $\{0,10,72,146\}$, & $\{0,11,105,134\}$, & $\{0,13,108,141\}$, & $\{0,14,84,139\}$,\\*
 & $\{0,17,113,138\}$, & $\{0,18,109,140\}$, & $\{0,19,98,152\}$, & $\{0,21,124,147\}$, & $\{0,22,107,137\}$,\\*
 & $\{0,26,97,156\}$, & $\{0,27,93,154\}$, & $\{0,34,110,145\}$, & $\{0,37,106,157\}$, & $\{0,38,116,155\}$,\\*
 & $\{0,41,118,160\}$, & $\{0,45,112,159\}$, & $\{0,46,102,150\}$, & $\{0,49,64,129\}$, & $\{0,57,100,158\}$.\\[3pt]
$v=333$ & $\{0,1,106,132\}$, & $\{0,2,66,136\}$, & $\{0,3,92,144\}$, & $\{0,5,67,90\}$, & $\{0,7,91,160\}$,\\*
 & $\{0,9,103,161\}$, & $\{0,10,93,150\}$, & $\{0,11,107,138\}$, & $\{0,13,72,159\}$, & $\{0,14,109,147\}$,\\*
 & $\{0,15,113,143\}$, & $\{0,17,88,156\}$, & $\{0,18,126,148\}$, & $\{0,19,101,154\}$, & $\{0,21,86,163\}$,\\*
 & $\{0,25,125,162\}$, & $\{0,27,102,149\}$, & $\{0,29,110,145\}$, & $\{0,33,112,151\}$, & $\{0,34,97,157\}$,\\*
 & $\{0,41,114,158\}$, & $\{0,42,120,166\}$, & $\{0,43,119,164\}$, & $\{0,49,55,129\}$, & $\{0,50,111,165\}$,\\*
 & $\{0,51,99,155\}$. &  &  &  & \\[3pt]
$v=345$ & $\{0,2,72,140\}$, & $\{0,3,91,162\}$, & $\{0,5,69,94\}$, & $\{0,6,98,149\}$, & $\{0,7,100,163\}$,\\*
 & $\{0,9,113,146\}$, & $\{0,10,59,154\}$, & $\{0,13,122,145\}$, & $\{0,14,101,167\}$, & $\{0,15,67,157\}$,\\*
 & $\{0,17,116,150\}$, & $\{0,18,121,147\}$, & $\{0,19,102,160\}$, & $\{0,21,117,148\}$, & $\{0,22,134,161\}$,\\*
 & $\{0,29,111,164\}$, & $\{0,30,110,166\}$, & $\{0,35,120,158\}$, & $\{0,37,114,155\}$, & $\{0,39,115,170\}$,\\*
 & $\{0,42,126,172\}$, & $\{0,43,124,171\}$, & $\{0,44,119,169\}$, & $\{0,54,65,151\}$, & $\{0,57,105,165\}$,\\*
 & $\{0,61,106,168\}$, & $\{0,73,74,152\}$. &  &  & \\[3pt]
$v=357$ & $\{0,1,100,160\}$, & $\{0,2,115,153\}$, & $\{0,5,72,148\}$, & $\{0,7,91,156\}$, & $\{0,9,126,155\}$,\\*
 & $\{0,10,102,173\}$, & $\{0,13,122,157\}$, & $\{0,14,132,154\}$, & $\{0,17,114,158\}$, & $\{0,18,119,145\}$,\\*
 & $\{0,19,108,169\}$, & $\{0,21,27,95\}$, & $\{0,23,111,165\}$, & $\{0,25,123,172\}$, & $\{0,30,105,168\}$,\\*
 & $\{0,31,137,170\}$, & $\{0,34,103,167\}$, & $\{0,37,120,161\}$, & $\{0,39,121,174\}$, & $\{0,42,128,178\}$,\\*
 & $\{0,43,130,177\}$, & $\{0,45,125,176\}$, & $\{0,46,116,175\}$, & $\{0,52,107,164\}$, & $\{0,56,104,166\}$,\\*
 & $\{0,58,73,152\}$, & $\{0,66,77,162\}$, & $\{0,78,81,171\}$. &  & \\[3pt]
$v=369$ & $\{0,6,103,158\}$, & $\{0,7,29,177\}$, & $\{0,9,104,172\}$, & $\{0,10,126,159\}$, & $\{0,11,92,166\}$,\\*
 & $\{0,13,128,153\}$, & $\{0,14,121,165\}$, & $\{0,17,122,171\}$, & $\{0,18,130,164\}$, & $\{0,19,139,160\}$,\\*
 & $\{0,23,133,168\}$, & $\{0,26,106,176\}$, & $\{0,27,125,156\}$, & $\{0,30,117,174\}$, & $\{0,37,113,180\}$,\\*
 & $\{0,38,127,169\}$, & $\{0,39,132,175\}$, & $\{0,41,124,183\}$, & $\{0,45,135,182\}$, & $\{0,46,134,184\}$,\\*
 & $\{0,51,99,162\}$, & $\{0,52,108,161\}$, & $\{0,58,119,181\}$, & $\{0,60,114,178\}$, & $\{0,65,66,167\}$,\\*
 & $\{0,69,72,147\}$, & $\{0,71,73,157\}$, & $\{0,77,82,173\}$, & $\{0,79,94,179\}$. & \\[3pt]
$v=381$ & $\{0,1,69,165\}$, & $\{0,3,106,180\}$, & $\{0,5,7,102\}$, & $\{0,10,131,160\}$, & $\{0,11,101,167\}$,\\*
 & $\{0,13,85,171\}$, & $\{0,14,126,163\}$, & $\{0,15,139,166\}$, & $\{0,17,128,162\}$, & $\{0,18,110,173\}$,\\*
 & $\{0,19,99,178\}$, & $\{0,21,146,168\}$, & $\{0,25,141,182\}$, & $\{0,26,134,169\}$, & $\{0,30,153,184\}$,\\*
 & $\{0,33,87,185\}$, & $\{0,38,127,170\}$, & $\{0,39,114,187\}$, & $\{0,42,135,179\}$, & $\{0,45,133,181\}$,\\*
 & $\{0,46,140,190\}$, & $\{0,47,138,189\}$, & $\{0,52,107,172\}$, & $\{0,53,115,175\}$, & $\{0,56,117,174\}$,\\*
 & $\{0,58,129,188\}$, & $\{0,64,113,183\}$, & $\{0,67,76,176\}$, & $\{0,77,83,161\}$, & $\{0,81,104,186\}$.\\[3pt]
$v=393$ & $\{0,2,81,98\}$, & $\{0,6,123,169\}$, & $\{0,7,90,174\}$, & $\{0,9,76,181\}$, & $\{0,10,128,171\}$,\\*
 & $\{0,11,119,158\}$, & $\{0,13,127,175\}$, & $\{0,14,86,193\}$, & $\{0,15,126,164\}$, & $\{0,18,148,170\}$,\\*
 & $\{0,19,125,184\}$, & $\{0,21,134,178\}$, & $\{0,23,26,176\}$, & $\{0,25,129,166\}$, & $\{0,27,124,187\}$,\\*
 & $\{0,29,120,188\}$, & $\{0,30,115,185\}$, & $\{0,31,102,182\}$, & $\{0,33,132,173\}$, & $\{0,34,103,190\}$,\\*
 & $\{0,35,101,189\}$, & $\{0,42,135,180\}$, & $\{0,47,136,191\}$, & $\{0,49,143,194\}$, & $\{0,50,142,196\}$,\\*
 & $\{0,52,112,168\}$, & $\{0,53,131,192\}$, & $\{0,58,133,195\}$, & $\{0,64,121,186\}$, & $\{0,73,74,183\}$,\\*
 & $\{0,77,82,177\}$. &  &  &  & \\[3pt]
$v=405$ & $\{0,1,80,101\}$, & $\{0,2,76,190\}$, & $\{0,5,162,175\}$, & $\{0,6,87,112\}$, & $\{0,9,111,180\}$,\\*
 & $\{0,10,105,194\}$, & $\{0,11,141,176\}$, & $\{0,14,108,196\}$, & $\{0,15,136,174\}$, & $\{0,17,135,181\}$,\\*
 & $\{0,18,134,173\}$, & $\{0,19,150,179\}$, & $\{0,22,151,178\}$, & $\{0,23,140,177\}$, & $\{0,26,109,187\}$,\\*
 & $\{0,30,120,193\}$, & $\{0,31,153,197\}$, & $\{0,33,110,201\}$, & $\{0,34,127,192\}$, & $\{0,41,144,186\}$,\\*
 & $\{0,43,113,169\}$, & $\{0,45,142,191\}$, & $\{0,47,133,185\}$, & $\{0,48,115,172\}$, & $\{0,50,148,202\}$,\\*
 & $\{0,51,147,200\}$, & $\{0,55,139,198\}$, & $\{0,58,119,183\}$, & $\{0,62,128,199\}$, & $\{0,63,123,195\}$,\\*
 & $\{0,68,75,167\}$, & $\{0,82,85,189\}$. &  &  & \\[3pt]
$v=417$ & $\{0,1,107,112\}$, & $\{0,2,118,203\}$, & $\{0,3,80,188\}$, & $\{0,6,78,88\}$, & $\{0,9,92,187\}$,\\*
 & $\{0,11,90,179\}$, & $\{0,13,138,184\}$, & $\{0,14,137,176\}$, & $\{0,15,109,205\}$, & $\{0,17,91,194\}$,\\*
 & $\{0,18,131,175\}$, & $\{0,19,140,183\}$, & $\{0,21,141,186\}$, & $\{0,22,132,191\}$, & $\{0,23,147,182\}$,\\*
 & $\{0,25,152,181\}$, & $\{0,26,126,196\}$, & $\{0,27,128,199\}$, & $\{0,30,117,193\}$, & $\{0,31,146,180\}$,\\*
 & $\{0,37,166,204\}$, & $\{0,41,160,202\}$, & $\{0,47,144,192\}$, & $\{0,49,148,200\}$, & $\{0,50,154,208\}$,\\*
 & $\{0,51,153,206\}$, & $\{0,55,139,197\}$, & $\{0,56,122,189\}$, & $\{0,57,143,207\}$, & $\{0,60,93,174\}$,\\*
 & $\{0,61,130,195\}$, & $\{0,62,135,198\}$, & $\{0,68,75,173\}$. &  & \\[3pt]
$v=429$ & $\{0,1,117,182\}$, & $\{0,2,87,207\}$, & $\{0,3,79,180\}$, & $\{0,7,26,115\}$, & $\{0,9,147,184\}$,\\*
 & $\{0,10,139,173\}$, & $\{0,11,91,197\}$, & $\{0,13,145,178\}$, & $\{0,14,95,206\}$, & $\{0,15,93,191\}$,\\*
 & $\{0,18,148,190\}$, & $\{0,21,143,200\}$, & $\{0,22,136,183\}$, & $\{0,23,158,193\}$, & $\{0,25,66,187\}$,\\*
 & $\{0,27,164,195\}$, & $\{0,29,119,203\}$, & $\{0,30,113,199\}$, & $\{0,38,134,209\}$, & $\{0,39,146,194\}$,\\*
 & $\{0,43,166,210\}$, & $\{0,45,133,185\}$, & $\{0,46,149,198\}$, & $\{0,50,150,201\}$, & $\{0,53,157,212\}$,\\*
 & $\{0,54,156,214\}$, & $\{0,59,153,213\}$, & $\{0,61,125,188\}$, & $\{0,62,131,204\}$, & $\{0,67,141,211\}$,\\*
 & $\{0,68,124,196\}$, & $\{0,71,77,189\}$, & $\{0,82,99,208\}$, & $\{0,92,97,202\}$. & \\[3pt]
$v=441$ & $\{0,1,133,200\}$, & $\{0,2,121,212\}$, & $\{0,3,103,184\}$, & $\{0,5,147,180\}$, & $\{0,6,130,189\}$,\\*
 & $\{0,7,198,213\}$, & $\{0,9,129,197\}$, & $\{0,10,92,105\}$, & $\{0,11,97,115\}$, & $\{0,17,148,187\}$,\\*
 & $\{0,19,146,193\}$, & $\{0,21,98,192\}$, & $\{0,22,167,201\}$, & $\{0,23,151,195\}$, & $\{0,25,168,194\}$,\\*
 & $\{0,29,125,214\}$, & $\{0,30,140,203\}$, & $\{0,35,153,190\}$, & $\{0,38,137,215\}$, & $\{0,41,134,217\}$,\\*
 & $\{0,42,164,207\}$, & $\{0,45,158,204\}$, & $\{0,48,136,186\}$, & $\{0,49,156,209\}$, & $\{0,51,152,208\}$,\\*
 & $\{0,54,162,220\}$, & $\{0,55,161,218\}$, & $\{0,61,135,211\}$, & $\{0,62,114,178\}$, & $\{0,65,149,219\}$,\\*
 & $\{0,66,126,205\}$, & $\{0,71,102,182\}$, & $\{0,72,141,216\}$, & $\{0,73,87,196\}$, & $\{0,85,112,202\}$.\\
\end{smallblocks}

\Needspace{8\baselineskip}

\end{document}